\documentclass[12pt,reqno]{amsart}

\usepackage{amsmath}
\usepackage{amsfonts}
\usepackage{amscd}
\usepackage{amssymb}
\usepackage{amsthm}
\usepackage{mathdots}
\usepackage{mathtools}
\usepackage{multicol}
\usepackage[utf8]{inputenc}
\usepackage{caption}
\usepackage{subcaption}
\usepackage{float}
\usepackage{graphicx}

\numberwithin{equation}{section}

\usepackage{mathpazo}
\usepackage[linktocpage=true, colorlinks=true, urlcolor=blue, citecolor=green!50!black, linkcolor=red]{hyperref}
\usepackage{mathrsfs}

\usepackage{tikz,tikz-cd, color}
\usepackage{adjustbox}

\usepackage{booktabs}
\usepackage{appendix}
\usetikzlibrary{matrix}
\usetikzlibrary{decorations.pathmorphing}
\usetikzlibrary{shapes.geometric, calc}

\tikzset{
  symbol/.style={
    draw=none,
    every to/.append style={
      edge node={node [sloped, allow upside down, auto=false]{$#1$}}}
  }
}

\usepackage{stmaryrd}
\usepackage{enumerate}
\usepackage{xcolor}

\usepackage[all]{xy}

\usepackage{tikz-3dplot}

\newtheorem{thm}{Theorem}[section]
\newtheorem{lem}[thm]{Lemma}
\newtheorem{prop}[thm]{Proposition}

\theoremstyle{definition}
\newtheorem{defn}[thm]{Definition}

\theoremstyle{remark}
\newtheorem{rem}[thm]{Remark}

\newcommand{\cC}{\mathcal{C}}

\newcommand{\ICp}{\mathcal{I}^{\mathbb{C}}_{\mathfrak{p}}}
\newcommand{\fp}{\mathfrak{p}}
\newcommand{\fn}{{\mathfrak{n}}}
\newcommand{\sigp}{\Sigma_{\mathfrak{p}}}
\newcommand{\rO}{\mathrm{O}}
\newcommand{\lotip}{L^2_1(\mathcal{I}_{\mathfrak{p}})}
\newcommand{\ip}{\mathcal{I}_{\mathfrak{p}}}
\newcommand{\rooti}{\mathbf{i}}

\DeclareMathOperator{\SO}{SO}

\title[Eigenvalues and constraints of critical $\mathbb{Z}_2$-harmonic forms on the sphere]%
{Eigenvalues and constraints\\
of critical $\mathbb{Z}_2$-harmonic forms on the sphere}

\author[]{Yinbang Lin}
\address{Department of Mathematics, University of Houston, Houston, TX 77024}
\email{yinbang.lin@gmail.com}

\subjclass[2020]{58J50}
\keywords{$\mathbb{Z}_2$-harmonic forms, spherical Laplacian, critical eigenvalues, critical eigensections, configurations on $S^2$}

\begin{document}

\begin{abstract}
    We study critical $\mathbb{Z}_2$-harmonic forms on the sphere.
    We prove that the cubic, icosahedral, and dodecahedral configurations admit infinitely many critical eigenvalues. 
    We also prove a constraint on the critical eigensections of the configuration of three pairs of antipodal points. 
\end{abstract}
\maketitle

\section{Introduction}

The study of $\mathbb{Z}_2$-harmonic forms and spinors originates from compactness and compactification problems in gauge theory. Taubes introduced harmonic $\mathbb{Z}_2$-spinors as a framework for describing renormalized limits of degenerating sequences of solutions \cite{Taubes2014}. Such limits arise in the compactification of moduli spaces of flat $PSL(2,\mathbb C)$-connections on $3$-manifolds \cite{Taubes2013}, in $SL(2,\mathbb C)$ analogues of the four-dimensional anti-self-dual equations, including the Kapustin--Witten equations \cite{T1}, in the Vafa--Witten equations \cite{T3}, and in Seiberg--Witten systems with multiple spinors \cite{HW15,T2}. As such sequences of solutions degenerate, their renormalized limits exhibit singular behavior along a codimension-two branch locus $\mathfrak{p}$.

In three dimensions, the simplest nontrivial local models for these singularities are cones over configurations of $2n$ distinct points on the unit sphere $S^2$. Taubes and Wu \cite{TaubesWuExamples} systematically constructed examples of such local models on $\mathbb{R}^3$. Upon restricting to $S^2$, these models correspond to eigensections of the Laplacian on a real line bundle $\mathcal{I}_{\mathfrak{p}} \to S^2 \setminus \mathfrak{p}$ with nontrivial holonomy around each point in $\mathfrak{p}$. By exploiting finite subgroups of $\SO(3)$, Taubes and Wu constructed explicit $\mathbb{Z}_2$-harmonic 1-forms and spinors using the symmetries of the tetrahedron, octahedron, and icosahedron.
A subsequent paper develops the configuration-space and topological properties of the associated twisted Laplacian eigenspaces on $S^2$ \cite{TaubesWu24}.

Chen and He \cite{chen2024existence} furthered this study, proving that for each positive integer $n$ there are infinitely many critical configurations (Definition \ref{defn:cr-conf}) of $2n$ points, while a generic configuration is noncritical.
They also showed that the tetrahedral eigensections are rigid.
More recently, Haydys, He, and Salm proved a deformation-rigidity theorem for minimal nondegenerate critical eigensections \cite{HHS26}.
Taubes and Wu also study a four-dimensional version in which the homogeneous $\mathbb{Z}_2$-harmonic $1$-forms, self-dual $2$-forms, and spinors on $\mathbb{R}^4$ have singular sets equal to cones on the $1$-skeleta of regular $4$-polytopes \cite{TaubesWu2026}. In that setting, homogeneity reduces the construction to eigenvalue problems on $S^3\setminus \Gamma$, where $\Gamma$ is the polytope graph.

In this paper, we extend the $S^2$ theory described above. Let $\mathcal C_{2n}$ denote the space of unordered $2n$ distinct points on $S^2$.
For each configuration $\mathfrak{p} \in \mathcal C_{2n}$, let $\rho \colon \pi_1(S^2 \setminus \mathfrak{p}) \to \mathbb Z_2$ be the monodromy representation, which sends each generator represented by a small loop circling any point of $\mathfrak{p}$ to $-1$.
This determines a real line bundle
$\mathcal{I}_{\mathfrak{p}} \to S^2 \setminus \mathfrak{p}$
and a double cover $ \pi\colon \sigp\to S^2$ branched along $\mathfrak{p}$.
The bundle $\mathcal{I}_{\mathfrak{p}}$ carries a flat metric and connection induced by $\rho$, and $\Delta$ denotes the associated Laplacian on its sections; its eigensections are understood in the weak sense, in the Sobolev space $\lotip$. An eigensection is \emph{critical} when its local expansion at every point of $\fp$ has vanishing leading term, and an eigenvalue is critical when it admits a critical eigensection. See Section \ref{sec:def-eigensections} and Definition \ref{defn:cr-conf} for the precise statements.

Inscribe a cube in the unit sphere $S^2$; we call the configuration of its eight vertices the \emph{cubic configuration}; \emph{icosahedral and dodecahedral configurations} are defined similarly. 
Our first main result is the following theorem.

\begin{thm}\label{thm:main-eigenval}
    For the cubic configuration $\mathfrak{p} \in \mathcal{C}_{8}$, the icosahedral configuration $\mathfrak{p}\in \mathcal{C}_{12}$, or the dodecahedral configuration $\fp\in \mathcal{C}_{20}$, there are infinitely many critical eigenvalues of the Laplacian $\Delta$ on $\mathcal{I}_{\mathfrak{p}}$.
\end{thm}

We prove Theorem \ref{thm:main-eigenval} by lifting the symmetry groups of the cube, icosahedron, and dodecahedron to the branched double cover $\Sigma_{\mathfrak{p}}$ and studying the Helmholtz equation on a fundamental domain subject to mixed boundary conditions. 
The symmetry of the extended solution forces the vanishing of the leading term of its local expansion at every point of $\fp$, which is precisely criticality. The method does \emph{not} apply to the octahedral configuration, whose full automorphism group does not lift to the branched double cover (Remark \ref{rem:octahedron}).

In addition to these results, we investigate algebraic constraints on configurations consisting of three antipodal pairs, proving the following.

\begin{thm}\label{thm:all-antipodal}
    Suppose $\fp=\{\,p_1,p_2,\dots, p_{6}\,\}\in \cC_{6}$ is a configuration consisting of $3$ pairs of antipodal points, such that $p_{2k-1}=-p_{2k}$ for $k=1,2,3$. Suppose $f$ is a critical eigensection of $\ICp$. Let $(a_j,b_j)$ be the coefficients of $z_{p_j}^{3/2}$ and $\Bar{z}_{p_j}^{3/2}$ in the expansion of $f$ around $p_j$. Then, $a_{2k-1}^2=b_{2k}^2$ and $a_{2k}^2=b_{2k-1}^2$ for $k=1,2,3$. 
\end{thm}

This statement grew out of the effort to prove that certain configurations should not be critical.
The proof exploits an algebraic identity of Chen--He \cite[Lem. 4.7]{chen2024existence} relating the leading coefficients of a critical eigensection at the points of $\fp$, applied to a family of rotation vector fields adapted to the antipodal pair.

\subsection*{Organization of the paper}
In Section 2, we review some basic definitions and facts from \cite{TaubesWu24} and \cite{chen2024existence}.
In Section 3, we prove Theorem \ref{thm:main-eigenval}. 
Finally, in Section 4, we prove Theorem \ref{thm:all-antipodal}.
In the appendices, we verify statements about liftings.

\subsection*{Acknowledgments} The author thanks Yingying Wu for helpful discussions.
\subsection*{Disclosure of AI use}
The author used Anthropic's Claude for copy-editing, drafting the \texttt{TikZ} figures, and performing the symbolic permutation computations reported in the appendices. All mathematical content has been verified by the author, who takes full responsibility for it.

\section{Basic definitions}
We introduce some basic definitions and notation in this section.

\subsection{Eigensections}\label{sec:def-eigensections}
Let $\iota\colon \sigp\to \sigp$ be the involution over $S^2$ switching the sheets of the double cover.
Then, a section of $\ip$ can be identified with an odd function $\tilde f$ on $\sigp\setminus \mathfrak{p}$ with respect to $\iota$, that is, $\tilde f(\iota(x))=-\tilde f(x)$ for every $x\in \sigp\setminus \mathfrak{p}$. See \cite[p.~4]{chen2024existence}.

Let $C_c^\infty(\mathcal{I}_{\mathfrak{p}})$ denote the space of smooth sections of $\mathcal{I}_{\mathfrak{p}}$
with compact support in $S^2 \setminus \mathfrak{p}$.
Define the $L^2$ norm by
\[
\|f\|_{L^2}^2 := \int_{S^2 \setminus \mathfrak{p}} |f|^2,
\]
and the Sobolev $L^2_1$ norm by
\[
\|f\|_{L^2_1}^2 := \int_{S^2 \setminus \mathfrak{p}} \bigl( |f|^2 + |df|^2 \bigr).
\]

The spaces $L^2(\mathcal{I}_{\mathfrak{p}})$ and $L^2_1(\mathcal{I}_{\mathfrak{p}})$ are defined as the completions
of $C_c^\infty(\mathcal{I}_{\mathfrak{p}})$ with respect to these norms.
An \emph{eigensection} $f \in L^2_1(\mathcal{I}_{\mathfrak{p}})$ is a nonzero section satisfying $-\Delta f = \lambda f$ in the weak sense: 
\[ \int_{S^2 \setminus \mathfrak{p}} \langle df, dh \rangle = \lambda \int_{S^2 \setminus \mathfrak{p}} f h \]
for all $h \in L^2_1(\mathcal{I}_{\mathfrak{p}})$ \cite[(1.3)]{TaubesWu24}.
Note that $\lambda>0$ automatically.

\subsection{Spherical coordinates}\label{sec:spherical-coords}
Let $x_1,x_2,x_3$ be the coordinates of $\mathbb{R}^3$. 
Let $\theta$ denote the colatitude angle, namely the one measured down from the north pole. 
Let $\phi$ denote the longitude angle, namely the one measured counter-clockwise from the positive $x_1$-axis in the $x_1x_2$-plane.
In terms of the spherical coordinates $(\theta,\phi)$, the spherical Laplacian takes the following form:
\begin{equation*}
    \Delta_{S^2} = \frac{1}{\sin\theta} \frac{\partial}{\partial \theta} \left( \sin\theta \frac{\partial }{\partial \theta} \right) + \frac{1}{\sin^2\theta} \frac{\partial^2 }{\partial \phi^2}
\end{equation*}

\subsection{Local expansions of eigensections}
Given $p\in \mathfrak{p}$, let $z=re^{i\alpha}$ be the complex coordinate centered at $p$ defined by the stereographic projection from $-p$. 
Suppose $f\in \lotip$ is an eigensection. Then, near $p$, we have a local expansion
\begin{align*}
    f(z,\bar z)=\Re\sum_{k\ge 0} a_k(1+u_k(r))\,z^{k+\frac12},
\end{align*}
where $u_k$ is a real-analytic function and $a_k\in \mathbb{C}$ \cite[\S 4]{TaubesWuExamples}. 

For $p_i \in \mathfrak{p}$, let $\fn_{p_i}(f)$ be the smallest integer $k$
such that the coefficient $a_k$ at $p_i$ is nonzero.
We define
\[
\operatorname{ord}(f) := \min_{p_i \in \mathfrak{p}} \fn_{p_i}(f),
\qquad
\mathfrak{p}_f := \{\, p_i \in \mathfrak{p} \mid \fn_{p_i}(f) = 0 \,\}.
\]
See \cite[Defn. 2.3]{chen2024existence}.

\begin{rem}\label{rem:conventions}
Throughout the paper, we pass freely between three equivalent descriptions of a local expansion at $p\in\fp$: the real form above; its complexification, in which a section of $\ICp:=\ip\otimes_{\mathbb R}\mathbb C$ is written $a_kz^{k+\frac12}+b_k\bar z^{k+\frac12}+O(r^{k+\frac32})$ with $a_k,b_k\in\mathbb C$ (as in Section \ref{sec:constraints}); and the expansion in the local coordinate $w$ on $\sigp$ with $w^2=z$, in which the same section appears as $a_kw^{2k+1}+b_k\bar w^{2k+1}+O(|w|^{2k+3})$ (as in Section \ref{sec:crit-eigenval}). In particular, $\fn_p(f)=k$ if and only if the leading exponent of $\tilde f$ at the corresponding branch point of $\sigp$ is $2k+1$.
\end{rem}

\begin{defn}[\text{\cite[Defn. 2.4]{chen2024existence}}]
    An eigensection $f$ of $\mathcal{I}_{\mathfrak{p}}$ is \emph{critical}
if $|df|$ extends to a H\"older continuous function on $S^2$
that vanishes at each point of $\mathfrak{p}$.
Equivalently, the eigensection $f$ is critical if and only if $\mathfrak{p}_f = \varnothing$.

\end{defn}
See also \cite[Lem. 4.3]{TaubesWu24}.

\begin{defn}\label{defn:cr-conf}
    A configuration $\mathfrak{p} \in \mathcal C_{2n}$ is \emph{critical}
if $\mathcal{I}_{\mathfrak{p}}$ admits a critical eigensection.
\end{defn}

\section{Critical eigenvalues}\label{sec:crit-eigenval}
In this section, we prove Theorem \ref{thm:main-eigenval}.
To do so, we lift the action of the automorphism group to $\sigp$, study the Helmholtz equation on a fundamental domain subject to mixed boundary conditions, and then show that the resulting solutions extend to critical eigensections.

In the following, $G\subset\rO(3)$ denotes a group of automorphisms of $S^2$ preserving $\fp$.
We can also view $S^2$ as the Riemann sphere and $\sigp$ as a Riemann surface.
Each (anti-)holomorphic automorphism of $S^2$ preserving $\mathfrak{p}$ lifts to an (anti-)holomorphic automorphism of $\sigp$ preserving $\mathfrak{p}$.
Let $\hat{G}$ be the group of (anti-)holomorphic automorphisms of $\sigp$ lifted from $S^2$ preserving $\mathfrak{p}$. 
We have an exact sequence of groups
\begin{align}\label{eq:ses-aut}
    1\to \mathbb{Z}_2\to \hat{G} \to G\to 1,
\end{align}
where $\mathbb{Z}_2$ is in the center of $\hat{G}$ and $-1$ corresponds to $\iota$. 
We want to lift the action of $G$ on $S^2$ to $\sigp$. This is equivalent to a splitting $G\to \hat{G}$ of \eqref{eq:ses-aut}.
See \cite[\S 5.2]{chen2024existence}.

\subsection{The cubic configuration}
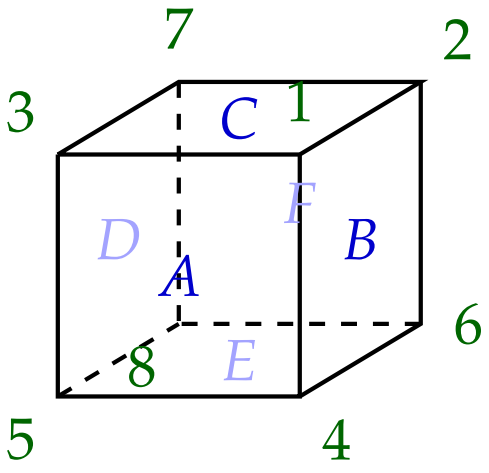
\begin{figure}[h]
\begin{tikzpicture}[
    x={(-0.5cm,-0.3cm)}, y={(1cm,0cm)}, z={(0cm,1cm)}, 
    scale=1.6, 
    >=stealth,
    node font=\small\sffamily\bfseries
]

    \coordinate (1) at (1,1,1);
    \coordinate (2) at (0,1,1);
    \coordinate (3) at (1,0,1);
    \coordinate (4) at (1,1,0);
    \coordinate (5) at (1,0,0);
    \coordinate (6) at (0,1,0);
    \coordinate (7) at (0,0,1);
    \coordinate (8) at (0,0,0);

    \draw[thick, dashed] (7) -- (8);
    \draw[thick, dashed] (5) -- (8);
    \draw[thick, dashed] (6) -- (8);

    \draw[thick] (3) -- (1) -- (2) -- (7) -- (3); 
    \draw[thick] (3) -- (5) -- (4) -- (1);       
    \draw[thick] (4) -- (6) -- (2);             

    \begin{scope}[text=green!40!black]
        \node[above=2pt] at (1) {$1$};
        \node[above right] at (2) {$2$};
        \node[above left] at (3) {$3$};
        \node[below right] at (4) {$4$};
        \node[below left] at (5) {$5$};
        \node[right=2pt] at (6) {$6$};
        \node[above=2pt] at (7) {$7$};
        \node[below left] at (8) {$8$};
    \end{scope}

    \begin{scope}[text=blue!80!black]
        \node at (1, 0.5, 0.5) {$A$}; 
        \node at (0.5, 1, 0.5) {$B$}; 
        \node at (0.5, 0.5, 1) {$C$}; 
    \end{scope}

    \begin{scope}[text=blue!20!white!80!blue]
        \node at (0.5, 0, 0.5) {$D$}; 
        \node at (0.5, 0.5, 0) {$E$}; 
        \node at (0, 0.5, 0.5) {$F$}; 
    \end{scope}

\end{tikzpicture}
\caption{The surface of the cube.}\label{fig:cube}\end{figure}

Inscribing a cube in the unit sphere, 
we consider the configuration $\fp$ of its vertices.
Then the branched double cover $\sigp$ is a surface of genus $3$, by Riemann--Hurwitz ($2g-2=2(-2)+8$, since $\sigp\to S^2$ branches at the $8$ vertices). 
Projecting the edges and faces of the cube from the center of the sphere gives a cellular decomposition of the sphere. 
For easier drawing, we represent the sphere by the boundary of the cube.
We label its faces with letters $A$ to $F$ and its vertices with numbers $1$ to $8$, as shown in Figure \ref{fig:cube}. 
We distinguish the two sheets of the pre-image of a face using $+$ and $-$. For example, the pre-image of $A$ contains $A^+$ and $A^-$. 
To obtain $\sigp$, we can glue two copies along four cuts, which are in red in Figure \ref{fig:two-cube}. 
\begin{figure}[h]
\begin{tikzpicture}[
    x={(-0.5cm,-0.3cm)}, y={(1cm,0cm)}, z={(0cm,1cm)}, 
    scale=1.6, 
    >=stealth
]

    \coordinate (1) at (1,1,1);
    \coordinate (2) at (0,1,1);
    \coordinate (3) at (1,0,1);
    \coordinate (4) at (1,1,0);
    \coordinate (5) at (1,0,0);
    \coordinate (6) at (0,1,0);
    \coordinate (7) at (0,0,1);
    \coordinate (8) at (0,0,0);

    \draw[thick, dashed] (7) -- (8);
    \draw[thick, dashed] (5) -- (8);
    \draw[red, thick, dashed] (6) -- (8);

    \draw[thick] (1) -- (2);
    \draw[red, thick] (1) -- (3);
    \draw[red, thick] (2) -- (7);
    \draw[thick] (7) -- (3) -- (5);
    \draw[red, thick] (5) -- (4);
    \draw[thick] (4) -- (1);       
    \draw[thick] (4) -- (6) -- (2);             

    \begin{scope}[text=green!40!black]
        \node[above=2pt] at (1) {$1$};
        \node[above right] at (2) {$2$};
        \node[above left] at (3) {$3$};
        \node[below right] at (4) {$4$};
        \node[below left] at (5) {$5$};
        \node[right=2pt] at (6) {$6$};
        \node[above=2pt] at (7) {$7$};
        \node[below left] at (8) {$8$};
    \end{scope}

    \begin{scope}[text=blue!80!black]
        \node at (1, 0.5, 0.5) {$A^+$}; 
        \node at (0.5, 1, 0.5) {$B^+$}; 
        \node at (0.5, 0.5, 1) {$C^+$}; 
    \end{scope}

    \begin{scope}[text=blue!20!white!80!blue]
        \node at (0.5, 0, 0.5) {$D^+$}; 
        \node at (0.5, 0.5, 0) {$E^+$}; 
        \node at (0, 0.5, 0.5) {$F^+$}; 
    \end{scope}

\end{tikzpicture}%
\quad\quad
\begin{tikzpicture}[
    x={(-0.5cm,-0.3cm)}, y={(1cm,0cm)}, z={(0cm,1cm)}, 
    scale=1.6, 
    >=stealth
]

    \coordinate (1) at (1,1,1);
    \coordinate (2) at (0,1,1);
    \coordinate (3) at (1,0,1);
    \coordinate (4) at (1,1,0);
    \coordinate (5) at (1,0,0);
    \coordinate (6) at (0,1,0);
    \coordinate (7) at (0,0,1);
    \coordinate (8) at (0,0,0);

    \draw[thick, dashed] (7) -- (8);
    \draw[thick, dashed] (5) -- (8);
    \draw[red, thick, dashed] (6) -- (8);

    \draw[thick] (1) -- (2);
    \draw[red, thick] (1) -- (3);
    \draw[red, thick] (2) -- (7);
    \draw[thick] (7) -- (3) -- (5);
    \draw[red, thick] (5) -- (4);
    \draw[thick] (4) -- (1);       
    \draw[thick] (4) -- (6) -- (2);             

    \begin{scope}[text=green!40!black]
        \node[above=2pt] at (1) {$1$};
        \node[above right] at (2) {$2$};
        \node[above left] at (3) {$3$};
        \node[below right] at (4) {$4$};
        \node[below left] at (5) {$5$};
        \node[right=2pt] at (6) {$6$};
        \node[above=2pt] at (7) {$7$};
        \node[below left] at (8) {$8$};
    \end{scope}

    \begin{scope}[text=blue!80!black]
        \node at (1, 0.5, 0.5) {$A^-$}; 
        \node at (0.5, 1, 0.5) {$B^-$}; 
        \node at (0.5, 0.5, 1) {$C^-$}; 
    \end{scope}

    \begin{scope}[text=blue!20!white!80!blue]
        \node at (0.5, 0, 0.5) {$D^-$}; 
        \node at (0.5, 0.5, 0) {$E^-$}; 
        \node at (0, 0.5, 0.5) {$F^-$}; 
    \end{scope}

\end{tikzpicture}
\caption{Gluing to get $\sigp$.}\label{fig:two-cube}\end{figure}

The automorphism group of the cube is isomorphic to $\mathbb{Z}_2\times \mathfrak{S}_4$; see, e.g., \cite[p.~34]{coxeter1973regular}.
Let $\tau$ denote the generator of $\mathbb{Z}_2$ and let $G=\mathbb{Z}_2\times \mathfrak{S}_4$.

We have the following lemma.

\begin{lem}\label{lem:cube-split}
    The exact sequence \eqref{eq:ses-aut} splits for the cubic configuration.
\end{lem}
\begin{proof}
    The labeling of vertices and faces on $\sigp$ is shown in Figure \ref{fig:two-cube}.
We lift the action of $\mathfrak{S}_4$ to $\Sigma_{\mathfrak{p}}$. 
    We define $\sigma_1$ as the following automorphism of $S^2$:
    \begin{itemize}
        \item Vertices: $(2\ 4\ 3)(5\ 7\ 6)$;
        \item Faces: $(A\ C\ B)(D\ F\ E)$. 
    \end{itemize}
    Its lift $\tilde\sigma_1$ acts on the signed faces by $(A^\pm\ C^\pm\ B^\mp)(D^\pm\ F^\mp\ E^\mp)$.
    Locally near the branch point over vertex $1$, $\tilde\sigma_1$ acts as the counter-clockwise rotation through an angle $2\pi/3$.
    We define $\sigma_0$ as the following automorphism of $S^2$:
    \begin{itemize}
        \item Vertices: $(1\ 7)(4\ 8)$;
        \item Faces: $(A\ D)(B\ F)$.
    \end{itemize}
    Its lift $\tilde\sigma_0$ acts on the signed faces by $(A^\pm\ D^\mp)(B^\pm\ F^\mp)$.
We define $\tau$ as the following automorphism of $S^2$:
\begin{itemize}
    \item Vertices: $(1\ 8)(2\ 5)(3\ 6)(4\ 7)$;
    \item Faces: $(A\ F)(B\ D)(C\ E)$.
\end{itemize}
Its lift $\tilde\tau$ acts on the signed faces by $(A^\pm\ F^\pm)(B^\pm \ D^\pm)(C^\pm\ E^\pm)$.
The group $\mathfrak{S}_4$ has a presentation
\begin{equation}\label{eq:s4-pres}
    \mathfrak{S}_4\cong \langle \sigma_0,\sigma_1\mid \sigma_0^2=\sigma_1^3=(\sigma_0\sigma_1^2)^4=1\rangle.
\end{equation}
Direct calculations show that $\tilde\sigma_0^2=\tilde\sigma_1^3=(\tilde\sigma_0\tilde\sigma_1^2)^4=1$, $\tilde\tau^2=1$, $\tilde\tau\tilde\sigma_0=\tilde\sigma_0\tilde\tau$, and $\tilde\tau\tilde\sigma_1=\tilde\sigma_1\tilde\tau$ as automorphisms of $\sigp$.
Since $\tilde\sigma_0,\tilde\sigma_1$ satisfy the same relations \eqref{eq:s4-pres} as $\sigma_0,\sigma_1$ do in $G$, and $\tilde\tau$ is central of order $2$ commuting with both, they define a splitting $G\to\hat G$ of \eqref{eq:ses-aut}, i.e.,\ a lift of the action of $G$ to $\Sigma_{\mathfrak{p}}$. For the complete verifications, see Appendix \ref{app:cubic-verification}.
\end{proof}

\begin{rem}\label{rem:octahedron}
    This lemma does not hold for the octahedral configuration: the automorphism group of the octahedron does not lift to its branched double cover. For example, lifting the rotation by $\pi/2$ around a vertex produces an automorphism of order $8$ rather than $4$, so the relation defining that rotation cannot be satisfied upstairs. Consequently, the method of this section does not produce critical eigenvalues for the octahedral configuration. 
The construction in \cite[\S 5, pp.~57--58]{TaubesWuExamples} uses the octahedral rotation group and a double cover branched over the eight vertices of a cube. It does not establish criticality for the six vertices of an octahedron.
\end{rem}

\begin{figure}[h]
\centering
\begin{tikzpicture}[scale=2.1]
    \coordinate (v5) at (0,0);
    \coordinate (v4) at (1,0);
    \coordinate (v1) at (1,1);
    \coordinate (v3) at (0,1);
    \coordinate (cA) at (0.5,0.5);      
    \coordinate (m14) at (1,0.5);       
    \coordinate (m13) at (0.5,1);       

    \coordinate (v6) at (2,0);
    \coordinate (v2) at (2,1);
    \coordinate (cB) at (1.5,0.5);      

    \fill[red!20]    (cA) -- (v1) -- (m14) -- cycle;   
    \fill[blue!16]   (cA) -- (v4) -- (m14) -- cycle;   
    \fill[green!18]  (cB) -- (v1) -- (m14) -- cycle;   
    \fill[orange!22] (cA) -- (v1) -- (m13) -- cycle;   

    \draw[dashed, gray]   (v5) -- (v1)  (v4) -- (v3)
                          (0.5,0) -- (0.5,1)  (0,0.5) -- (1,0.5);
    \draw[dashed, gray]   (v4) -- (v2)  (v6) -- (v1)
                          (1.5,0) -- (1.5,1)  (1,0.5) -- (2,0.5);

    \draw[thick] (v5) -- (v4) -- (v1) -- (v3) -- cycle;
    \draw[thick] (v4) -- (v6) -- (v2) -- (v1);

    \draw[red!80!black, very thick] (cA) -- (m14);
    \draw[red!80!black, very thick] (v1) -- (m14);
    \draw[red!80!black, very thick] (v1) -- (cA);
    \node[red!80!black, font=\small, fill=white, inner sep=1pt] at (0.75,0.5)  {I};
    \node[red!80!black, font=\small, fill=white, inner sep=1pt] at (1.0,0.75)  {II};
    \node[red!80!black, font=\small, fill=white, inner sep=1pt] at (0.75,0.75) {III};

    \node[below left]  at (v5) {$5$};
    \node[below right] at (v4) {$4$};
    \node[above right, red!80!black, font=\bfseries] at (v1) {$1$};
    \node[above left]  at (v3) {$3$};
    \node[below right] at (v6) {$6$};
    \node[above right] at (v2) {$2$};

    \node[font=\small] at (0.90,0.62) {$\Omega$};
    \node[font=\small] at (0.85,0.33) {$\Omega_1$};
    \node[font=\small] at (1.19,0.67) {$\Omega_2$};
    \node[font=\small] at (0.63,0.88) {$\Omega_3$};
    \node at (0.22,0.30) {$A^+$};
    \node at (1.75,0.28) {$B^+$};
\end{tikzpicture}
\caption{The fundamental domain $\Omega$ (red) inside the face $A^+$, its three open edges I, II, III, and the three chambers $\Omega_1,\Omega_2,\Omega_3$ adjacent to it across those edges.
}\label{fig:fun}
\end{figure}
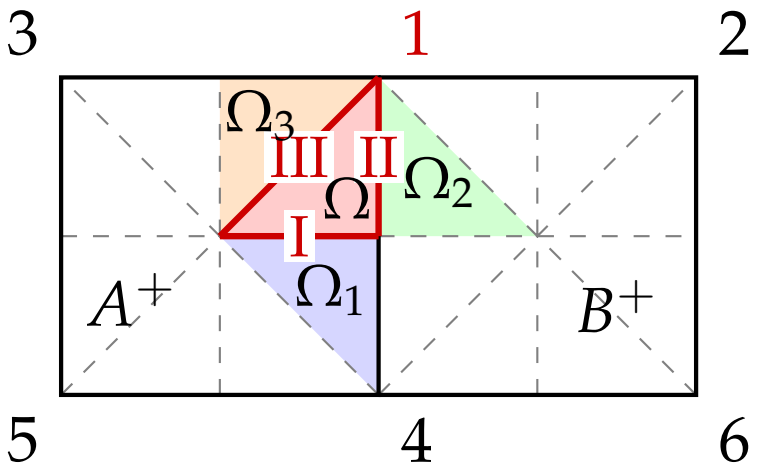

We divide the face $A^+$ into eight triangles and label one of them as $\Omega$, which is pictured in Figure \ref{fig:fun}. We label its edges I, II, and III.
The translates of $\Omega$ under $\hat{G}$ cover $\sigp$ and they overlap only on the edges.
By a slight abuse of terminology, we call $\Omega$ the \emph{fundamental domain}.
As shown in Figure \ref{fig:fun}, write $\Omega_1,\Omega_2,\Omega_3$ for the chambers adjacent to $\Omega$ across the \emph{open} edges I, II, III respectively. The elements of $\hat G$ carrying $\Omega$ onto them are
\begin{align}
    \Omega\longrightarrow\Omega_1:\qquad &\tilde\sigma_1\,\tilde\sigma_0\,\tilde\sigma_1^{-1}\,\tilde\tau\,\tilde\sigma_0\,\tilde\sigma_1,\label{eq:cube-w1}\\
    \Omega\longrightarrow\Omega_2:\qquad &\iota\,\tilde\sigma_1\,\tilde\sigma_0\,\tilde\sigma_1^{-1}\,\tilde\sigma_0\,\tilde\sigma_1\,\tilde\sigma_0,\label{eq:cube-w2}\\
    \Omega\longrightarrow\Omega_3:\qquad &\tilde\sigma_0\,\tilde\sigma_1\,\tilde\sigma_0\,\tilde\sigma_1^{-1}\,\tilde\sigma_0.\label{eq:cube-w3}
\end{align}
Each is an involution, being the reflection in the corresponding edge. These identifications are verified step by step in Appendix \ref{subsect:trans}.

We consider the Helmholtz equation 
\begin{align}\label{eq:helmholtz}
    \Delta f=-\lambda f
\end{align}
in the fundamental domain $\Omega$, under the following boundary conditions:
\begin{equation}\label{eq:mixed-boundary-cube}
\begin{cases} 
      f=0 & \text{on II}  \\
      \partial_n f=0   & \text{on I and III } \\
\end{cases}
\end{equation}
There are nontrivial solutions to the Helmholtz equation \eqref{eq:helmholtz}. See, e.g., \cite[p.~286]{mclean2000strongly}. 
By interior elliptic regularity, together with boundary regularity along the smooth portions of $\partial\Omega$, any such solution $f$ is smooth on $\overline{\Omega}$ away from the vertices of $\Omega$. See \cite[\S 6.3]{evans2010partial} and \cite[Thms. 4.18 and 7.9]{mclean2000strongly}.
Let $f$ be a solution on $\Omega$. We extend $f$ to an odd function $\tilde f$ on $\sigp$, i.e., $\tilde f(\iota(x))=-\tilde f(x)$, which then corresponds to an eigensection of $\mathcal{I}_\mathfrak{p}$ (Section \ref{sec:def-eigensections}). 
We next extend $f$ to $\tilde f$ on $\Omega_1$, $\Omega_2$, and $\Omega_3$ by the following rules:
\begin{itemize}
    \item ($\Omega_1$) $\tilde f(\tilde\sigma_1\,\tilde\sigma_0\,\tilde\sigma_1^{-1}\,\tilde\tau\,\tilde\sigma_0\,\tilde\sigma_1(x))=f(x)$;
    \item ($\Omega_2$) $\tilde f(\iota\,\tilde\sigma_1\,\tilde\sigma_0\,\tilde\sigma_1^{-1}\,\tilde\sigma_0\,\tilde\sigma_1\,\tilde\sigma_0(x))=-f(x)$;
    \item ($\Omega_3$) $\tilde f(\tilde\sigma_0\,\tilde\sigma_1\,\tilde\sigma_0\,\tilde\sigma_1^{-1}\,\tilde\sigma_0(x))=f(x)$.
\end{itemize}
The extension $\tilde f$ can be defined over the entire $\sigp$ in a similar way, using the translates of $\Omega$ under $\hat G$.
The boundary conditions \eqref{eq:mixed-boundary-cube} ensure that the function values are compatible on the edges of different regions.
The extension $\tilde{f}$ is a smooth solution of \eqref{eq:helmholtz} on $\sigp\setminus \pi^{-1}(\fp)$ and thus on all of $\sigp$.
Note that $\tilde f$ is invariant under the symmetries of the cube, which do not include $\iota$.

We can consider other sets of mixed boundary conditions on $\Omega$ giving eigensections in other isotypic components of $\hat G$. But we do not need them here.

\begin{proof}[Proof of Theorem \ref{thm:main-eigenval}, cubic case]
    According to Lemma \ref{lem:cube-split}, the action of $G$ lifts to $\sigp$. 
    We must produce infinitely many eigenvalues.  The Laplacian on $\Omega$ subject
    to \eqref{eq:mixed-boundary-cube} is self-adjoint with compact inverse, the
    Dirichlet condition on $\mathrm{II}$ giving coercivity and $\Omega$ being bounded
    with piecewise smooth boundary; its spectrum is therefore discrete and unbounded,
    so there are eigenvalues $0<\lambda_1\leq\lambda_2\leq\cdots\to\infty$ with an
    $L^2$-orthonormal basis of eigenfunctions.  See, e.g., \cite[\S 6.5]{evans2010partial}.
    We can translate the values out to other chambers as above, and obtain, for each
    such $\lambda_i$, an odd eigenfunction $\tilde f$ on $\sigp$ with
    $\Delta \tilde f=-\lambda_i\tilde f$; distinct $\lambda_i$ give distinct
    eigensections of $\Delta$ on $\mathcal I_\fp$, so it suffices to show each $\tilde f$ is
    critical.

    We consider the expansion of $\tilde f$ around $p_l$:
    \begin{equation}\label{eq:loc-exp}
        \tilde f(w_l,\Bar{w}_l)=a_lw_l^{2n_l+1}+b_l\Bar{w}_l^{2n_l+1}+O(|w_l|^{2n_l+3}).
    \end{equation}
    On the other hand, let $\sigma_l$ denote the rotation by $2\pi/3$ around the vertex $p_l$, and let $\tilde\sigma_l\in\hat G$ be its lift fixing the branch point over $p_l$. Then,
    \begin{align*}
        \tilde\sigma_l.\tilde f(w_l,\Bar{w}_l)=a_l(e^{2\pi i/3}w_l)^{2n_l+1}+b_l(e^{-2\pi i/3}\Bar{w}_l)^{2n_l+1}+O(|w_l|^{2n_l+3}).
    \end{align*}
According to our construction, $\tilde\sigma_l.\tilde f=\tilde f$. Therefore, $2n_l+1\equiv 0\mod 3$.
In particular, $n_l\geq 1$ and $\tilde f$ is critical.    
\end{proof}

\subsection{The icosahedral configuration}
We prove the icosahedral case of Theorem \ref{thm:main-eigenval} in this subsection.

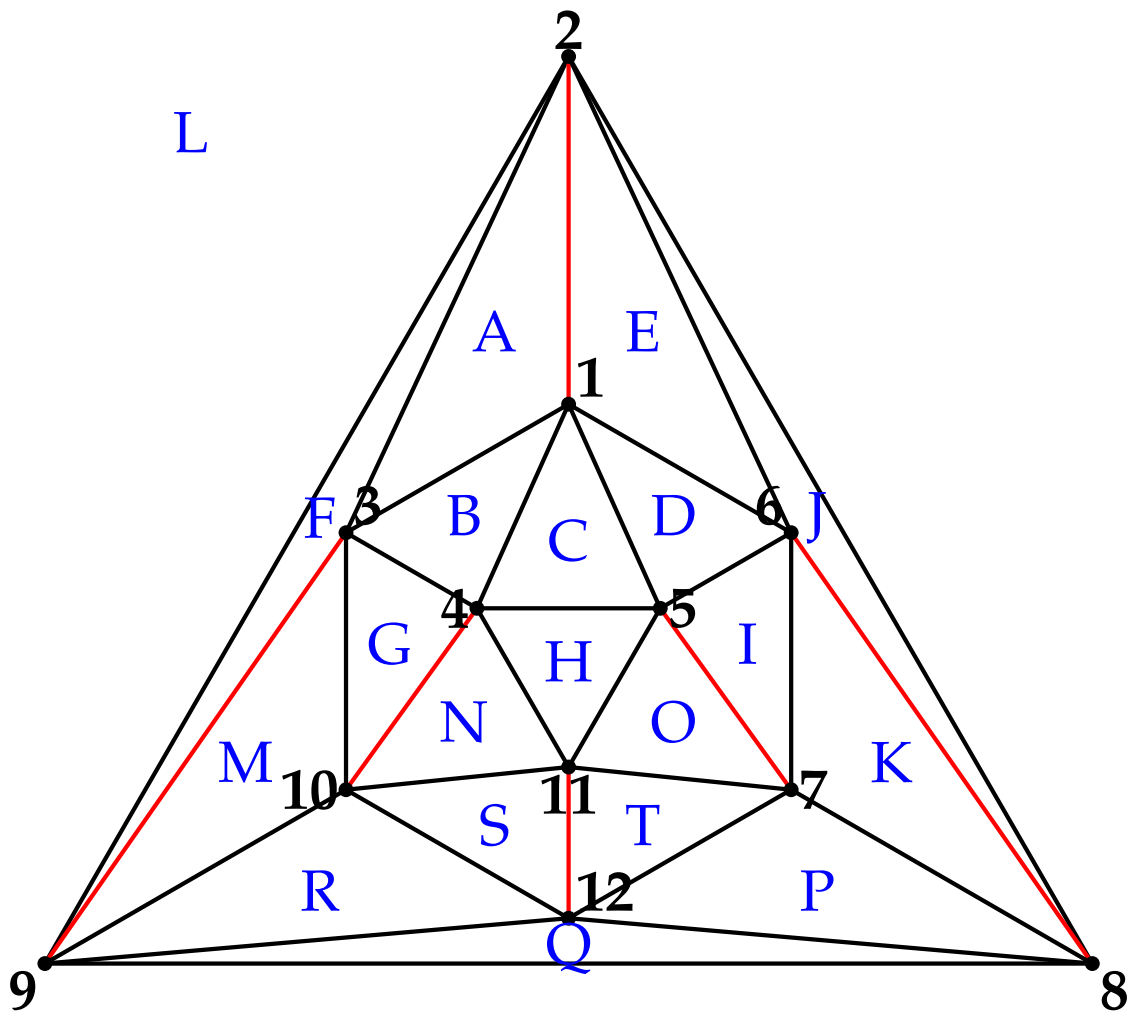
\begin{figure}[h]
\centering
\begin{tikzpicture}[scale=1, line join=round, line cap=round, >=stealth]

  \coordinate (2) at (90:4);
  \coordinate (9) at (210:4);
  \coordinate (8) at (330:4);

  \coordinate (1) at (90:1.7);
  \coordinate (3) at (150:1.7);
  \coordinate (10) at (210:1.7);
  \coordinate (12) at (270:1.7);
  \coordinate (7) at (330:1.7);
  \coordinate (6) at (30:1.7);

  \coordinate (11) at (270:0.7);
  \coordinate (5) at (30:0.7);
  \coordinate (4) at (150:0.7);

  \draw[thick] (2) -- (9) -- (8) -- cycle;
  
  \draw[thick] (1) -- (3) -- (10) -- (12) -- (7) -- (6) -- cycle;
  
  \draw[thick] (11) -- (5) -- (4) -- cycle;

  \draw[thick] (2) -- (3);
  \draw[thick, red] (2) -- (1);
  \draw[thick] (2) -- (6);
  \draw[thick, red] (9) -- (3);
  \draw[thick] (9) -- (10);
  \draw[thick] (9) -- (12);
  \draw[thick, red] (8) -- (6);
  \draw[thick] (8) -- (7);
  \draw[thick] (8) -- (12);

  \draw[thick] (1) -- (4);
  \draw[thick] (1) -- (5);
  \draw[thick] (3) -- (4);
  \draw[thick, red] (10) -- (4);
  \draw[thick] (10) -- (11);
  \draw[thick, red] (12) -- (11);
  \draw[thick] (7) -- (11);
  \draw[thick, red] (7) -- (5);
  \draw[thick] (6) -- (5);

  \foreach \v/\pos in {2/above, 9/below left, 8/below right, 1/above right, 3/above right, 10/left, 12/above right, 7/right, 6/above left, 11/below, 5/right, 4/left} {
    \fill (\v) circle (1.4pt) node[\pos, font=\small\bfseries, inner sep=1.2pt] {\v};
  }

  \tikzset{face label/.style={font=\small\color{blue}}}
  
  \node[face label] at (barycentric cs:2=1,3=1,1=1) {A};
  \node[face label] at (barycentric cs:2=1,1=1,6=1) {E};
  \node[face label] at (barycentric cs:2=1,6=1,8=1) {J};
  \node[face label] at (barycentric cs:8=1,6=1,7=1) {K};
  \node[face label] at (barycentric cs:8=1,7=1,12=1) {P};
  \node[face label] at (barycentric cs:8=1,12=1,9=1) {Q};
  \node[face label] at (barycentric cs:9=1,12=1,10=1) {R};
  \node[face label] at (barycentric cs:9=1,10=1,3=1) {M};
  \node[face label] at (barycentric cs:9=1,3=1,2=1) {F};

  \node[face label] at (barycentric cs:1=1,3=1,4=1) {B};
  \node[face label] at (barycentric cs:3=1,10=1,4=1) {G};
  \node[face label] at (barycentric cs:10=1,12=1,11=1) {S};
  \node[face label] at (barycentric cs:12=1,7=1,11=1) {T};
  \node[face label] at (barycentric cs:7=1,6=1,5=1) {I};
  \node[face label] at (barycentric cs:6=1,1=1,5=1) {D};

  \node[face label] at (barycentric cs:1=1,4=1,5=1) {C};
  \node[face label] at (barycentric cs:10=1,4=1,11=1) {N};
  \node[face label] at (barycentric cs:7=1,11=1,5=1) {O};

  \node[face label] at (barycentric cs:4=1,11=1,5=1) {H};

  \node[face label] at (-2.5, 3.5) {L};

\end{tikzpicture}\caption{The Schlegel diagram of the regular icosahedron.}
\label{fig:sch-ico}
\end{figure}

To make the labeling clearer, we use the Schlegel diagram of the regular icosahedron, which is shown in Figure \ref{fig:sch-ico}, where the vertices are labeled $1$ through $12$ and the faces $A$ through $T$. 
We cut along the red edges to glue two copies and obtain the branched double cover $\sigp$, which has genus $5$ by Riemann--Hurwitz. We distinguish the two pre-images of a face by $+$ and $-$ as before.

Let $\sigma_0$ be the rotation by $\pi$ around the axis through the midpoints of the edges $\{1,2\}$ and $\{11,12\}$. It maps vertices and faces according to the following:
\begin{itemize}
    \item Vertices: $(1\ 2)(3\ 6)(4\ 8)(5\ 9)(7\ 10)(11\ 12)$;
    \item Faces: $(A\ E)(B\ J)(C\ L)(D\ F)(G\ K)(H\ Q)(I\ M)(N\ P)(O\ R)(S\ T)$.
\end{itemize}  
Let $\sigma_1$ denote the rotation by $2\pi/5$ around the axis through $1$ and $12$. It maps vertices and faces according to the following:
\begin{itemize}
    \item Vertices: $(2\ 3\ 4\ 5\ 6)(7\ 8\ 9\ 10\ 11)$;
    \item Faces: $(A\ B\ C\ D\ E)(F\ G\ H\ I\ J)(K\ L\ M\ N\ O)(P\ Q\ R\ S\ T)$. 
\end{itemize}
Let $\tau$ denote the antipodal map. It maps vertices and faces according to the following:
\begin{itemize}
    \item Vertices: $(1\ 12)(2\ 11)(3\ 7)(4\ 8)(5\ 9)(6\ 10)$;
    \item Faces: $(A\ T)(B\ P)(C\ Q)(D\ R)(E\ S)(F\ O)(G\ K)(H\ L)(I\ M)(J\ N)$. 
\end{itemize}
The automorphism group of the icosahedron is isomorphic to $\mathbb{Z}_2\times \mathfrak{A}_5$, where $\mathbb{Z}_2$ is generated by the antipodal map $\tau$ and $\mathfrak{A}_5$ consists of the rotations of the icosahedron. 
The factor $\mathfrak{A}_5$ has a presentation
\begin{equation}\label{eq:alt5}
    \mathfrak{A}_5
    \cong \langle \sigma_1, \sigma_0 \mid \sigma_1^5 = \sigma_0^2 = (\sigma_1\sigma_0)^3 = 1 \rangle.
\end{equation}

We define an automorphism $\tilde\sigma_0$ of $\sigp$, which will be a lift of $\sigma_0$, as follows:
\begin{equation*}
    (A^\pm\ E^\pm)(B^\pm\ J^\pm)(C^\pm\ L^\pm)(D^\pm\ F^\pm)(G^\pm\ K^\mp)(H^\pm\ Q^\pm)(I^\pm\ M^\mp)(N^\pm\ P^\pm)(O^\pm\ R^\pm)(S^\pm\ T^\pm).
\end{equation*}
We define an automorphism $\tilde\sigma_1$ of $\sigp$, which will be a lift of $\sigma_1$, as follows:
\begin{equation*}
(A^\pm\ B^\mp\ C^\pm\ D^\mp\ E^\pm)(F^\pm\ G^\mp\ H^\pm\ I^\mp\ J^\pm)(O^\pm\ K^\mp\ L^\pm\ M^\mp\ N^\pm)(T^\pm\ P^\mp\ Q^\pm\ R^\mp\ S^\pm).
\end{equation*}
We define an automorphism $\tilde\tau$ of $\sigp$, which will be a lift of $\tau$, as follows:
\begin{equation*}
    (A^\pm\ T^\pm)(B^\pm\ P^\pm)(C^\pm\ Q^\pm)(D^\pm\ R^\pm)(E^\pm\ S^\pm)(F^\pm\ O^\pm)(G^\pm\ K^\pm)(H^\pm\ L^\pm)(I^\pm\ M^\pm)(J^\pm\ N^\pm).
\end{equation*}
One can check that $\tilde\sigma_0$, $\tilde\sigma_1$, and $\tilde\tau$ are indeed continuous by checking each edge, including the two edges for each cut.
Direct calculations show that $\tilde\tau$ commutes with $\tilde\sigma_0$ and $\tilde\sigma_1$. Furthermore, $\tilde\sigma_0$ and $\tilde\sigma_1$
satisfy the same relations as in \eqref{eq:alt5}: $\tilde\sigma_1^5 = \tilde\sigma_0^2 = (\tilde\sigma_1\tilde\sigma_0)^3 = 1$. These relations, and the continuity of the three lifts, are verified in Appendix \ref{app:icosahedral-verification}.

As before, we denote the sheet-changing involution by $\iota$.
Then, we have shown the following.

\begin{lem}\label{lem:split-ico}
    The exact sequence \eqref{eq:ses-aut} splits for the icosahedral configuration, where $G\cong \mathbb{Z}_2\times \mathfrak{A}_5$.
\end{lem}

\begin{figure}
    \centering
    \begin{tikzpicture}[scale=1]
    \coordinate (V1) at (90:2);   
    \coordinate (V2) at (210:2);  
    \coordinate (V3) at (330:2);  

    \coordinate (C) at (0,0);

    \coordinate (M12) at (150:1); 
    \coordinate (M23) at (270:1); 
    \coordinate (M31) at (30:1);  

    \coordinate (V4) at ({2*sqrt(3)},2);

    \coordinate (Cp) at ({sqrt(3)},1);

    \coordinate (M34) at ($ (V3)!.5!(V4) $); 
    \coordinate (M41) at ($ (V4)!.5!(V1) $); 

    \fill[red!20]    (C) -- (V1) -- (M31) -- cycle;   
    \fill[blue!16]   (C) -- (V1) -- (M12) -- cycle;   
    \fill[green!18]  (C) -- (V3) -- (M31) -- cycle;   
    \draw[thick] (V1) -- (V2) -- (V3) -- cycle;
    \draw[dashed] (V1) -- (M23);
    \draw[dashed] (V2) -- (M31);
    \draw[dashed] (V3) -- (M12);

    \fill[orange!22] (Cp) -- (V1) -- (M31) -- cycle;   
    \draw[thick] (V3) -- (V4) -- (V1);
    \draw[dashed] (V1) -- (M34);
    \draw[dashed] (V3) -- (M41);
    \draw[dashed] (V4) -- (M31);

    \draw[red, thick] (C) -- (V1) node[pos=0.5, left, xshift=-1pt] {I};
    
    \draw[red, thick] (C) -- (M31) node[pos=0.5, below, yshift=-1pt] {II};
    
    \draw[red, thick] (V1) -- (M31) node[pos=0.5, fill=white, inner sep=1pt] {III};

    \node[above] at (V1) {1};
    \node[below left] at (V2) {2};
    \node[below right] at (V3) {3};
    \node[right] at (V4) {4};

    \fill (C) circle (0.5pt);
    \fill (Cp) circle (0.5pt);
    \fill (M31) circle (0.5pt);
    
    \node at (60:0.8) {$\Omega$};
    
    \node at (120:0.8) {$\Omega_1$};
    
    \node at (0:0.8) {$\Omega_2$};

    \node at (0.87,1.17) {$\Omega_3$};

    \node[below=1.7cm] at (C) {$A^+$};
    \node[right=0.7cm] at (Cp) {$B^+$};
\end{tikzpicture}
    \caption{The fundamental domain in the icosahedral case, together with its translate $\Omega_3$ across edge III, where $\Omega_3$ lies in the equilateral triangle $(1,3,4)$ making up the neighboring face $B^+$.}
    \label{fig:fun-ico}
\end{figure}
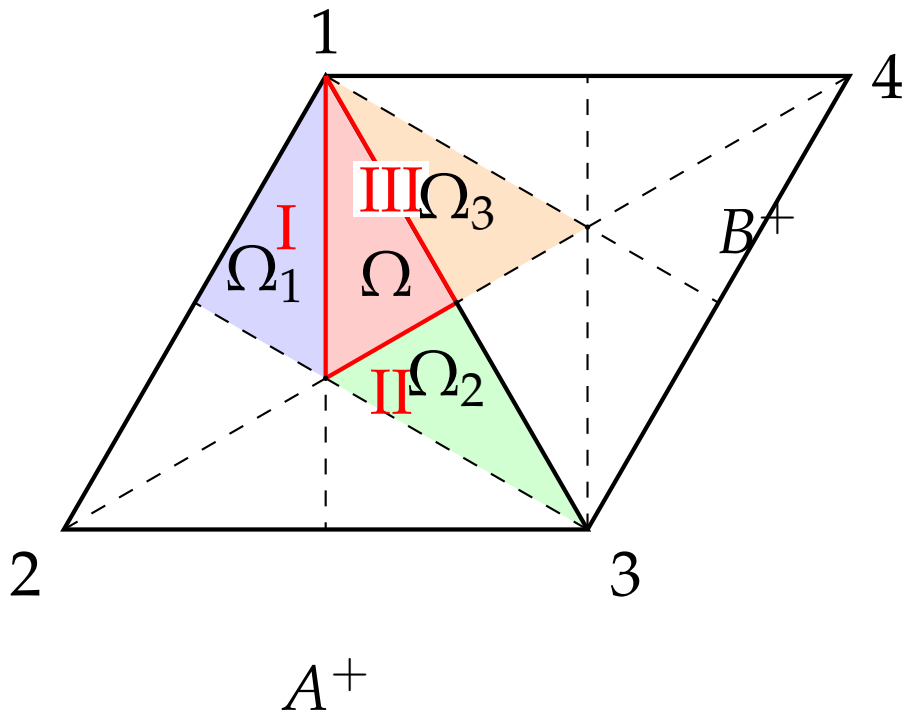
As pictured in Figure \ref{fig:fun-ico}, set $\tilde R := \tilde\sigma_0\,\tilde\sigma_1^{2}\,\tilde\sigma_0\,\tilde\sigma_1^{-2}\,\tilde\tau\,\tilde\sigma_0$. Then $\tilde R$ sends $\Omega$ to $\Omega_3$, the translate of $\Omega$ across edge III lying in the neighboring face $B^+$; the element $\iota\,\tilde\sigma_1^{-1}\tilde R$ sends $\Omega$ to $\Omega_1$; and $\iota\,\tilde\sigma_1^{-1}\tilde\sigma_0\tilde\sigma_1\tilde\sigma_0\tilde\sigma_1^{-1}\tilde\tau\tilde\sigma_0\tilde\sigma_1$ sends $\Omega$ to $\Omega_2$. These identifications are verified step by step in Appendix \ref{app:icosahedral-verification} (Table \ref{tab:ico-traces}).

Consider the boundary conditions:
\begin{equation*}
\begin{cases} 
      f=0 & \text{on I and II }  \\
      \partial_n f=0   & \text{on III } \\
\end{cases}
\end{equation*}
Then, similar to the cubic case, we can extend any solution $f$ of the equation \eqref{eq:helmholtz} on $\Omega$ to an odd function $\tilde f$ on $\sigp$, which also solves the equation.
We also have the expansion \eqref{eq:loc-exp}. 
Let $\sigma_l$ denote the rotation by $2\pi/5$ around the vertex $p_l$, and let $\tilde\sigma_l\in\hat G$ be its lift fixing the branch point over $p_l$ via the splitting (Lemma \ref{lem:split-ico}). A direct computation of this lift (cf. also the computation of $\tilde R$ above) shows that $\tilde\sigma_l$ acts on the local coordinate $w_l$ by $e^{6\pi i/5}$, i.e., as the rotation by $6\pi/5$. 
Then,
\begin{align*}
    \tilde\sigma_l.\tilde f(w_l,\Bar{w}_l)=a_l(e^{6\pi i/5}w_l)^{2n_l+1}+b_l(e^{-6\pi i/5}\Bar{w}_l)^{2n_l+1}+O(|w_l|^{2n_l+3}).
\end{align*}
As in the cubic case, $\tilde\sigma_l.\tilde f=\tilde f$, so $3(2n_l+1)\equiv 0 \mod 5$, for $l=1,\dots, 12$; since $\gcd(3,5)=1$, this is equivalent to $2n_l+1\equiv 0\mod 5$. In particular, $n_l\geq 2$ and $\tilde f$ is critical. 
Thus, we have proven Theorem \ref{thm:main-eigenval} in the icosahedral case.

The eigensections constructed above are invariant under the action of $G\cong \mathbb{Z}_2\times \mathfrak{A}_5$.

\subsection{The dodecahedral configuration}\label{sec:dodecahedral}
We prove the dodecahedral case of Theorem \ref{thm:main-eigenval} in this subsection.

\begin{figure}[h]
\centering
\begin{tikzpicture}[scale=0.78, line join=round, line cap=round, >=stealth]
  \foreach \k/\n in {0/1,1/2,2/3,3/4,4/5}
     {\coordinate (\n) at ({126+72*\k}:1.3);}
  \foreach \a/\n in {126/6,162/7,198/8,234/9,270/10,306/11,342/12,18/13,54/14,90/15}
     {\coordinate (\n) at (\a:2.45);}
  \foreach \k/\n in {0/16,1/17,2/18,3/19,4/20}
     {\coordinate (\n) at ({90+72*\k}:4.2);}

  \draw[thick] (1)--(2)--(3)--(4)--(5)--cycle;
  \draw[thick] (6)--(7)--(8)--(9)--(10)--(11)--(12)--(13)--(14)--(15)--cycle;
  \draw[thick] (16)--(17)--(18)--(19)--(20)--cycle;
  \draw[thick,red] (1)--(6);   \draw[thick,red] (2)--(8);   \draw[thick,red] (3)--(10);
  \draw[thick,red] (4)--(12);  \draw[thick,red] (5)--(14);
  \draw[thick,red] (15)--(16); \draw[thick,red] (7)--(17);  \draw[thick,red] (9)--(18);
  \draw[thick,red] (11)--(19); \draw[thick,red] (13)--(20);

  \foreach \n in {1,...,20}{\fill (\n) circle (1.6pt);}
  \foreach \k/\n in {0/1,1/2,2/3,3/4,4/5}
     {\node[font=\small\bfseries] at ({126+72*\k}:0.98) {\n};}
  \foreach \a/\n in {126/6,162/7,198/8,234/9,270/10,306/11,342/12,18/13,54/14,90/15}
     {\node[font=\small\bfseries] at ({\a-11}:2.62) {\n};}
  \foreach \k/\n in {0/16,1/17,2/18,3/19,4/20}
     {\node[font=\small\bfseries] at ({90+72*\k}:4.5) {\n};}

  \tikzset{fl/.style={font=\small\color{blue}}}
  \node[fl] at (0,0) {$A$};
  \foreach \k/\n in {0/B,1/C,2/D,3/E,4/F}{\node[fl] at ({162+72*\k}:1.88) {$\n$};}
  \foreach \k/\n in {0/G,1/H,2/I,3/J,4/K}{\node[fl] at ({126+72*\k}:3.05) {$\n$};}
  \node[fl] at (126:4.15) {$L$};
\end{tikzpicture}
\caption{The Schlegel diagram of the regular dodecahedron. We cut along the ten red edges to glue two copies of $S^2$ and obtain $\sigp$.}
\label{fig:sch-dod}
\end{figure}
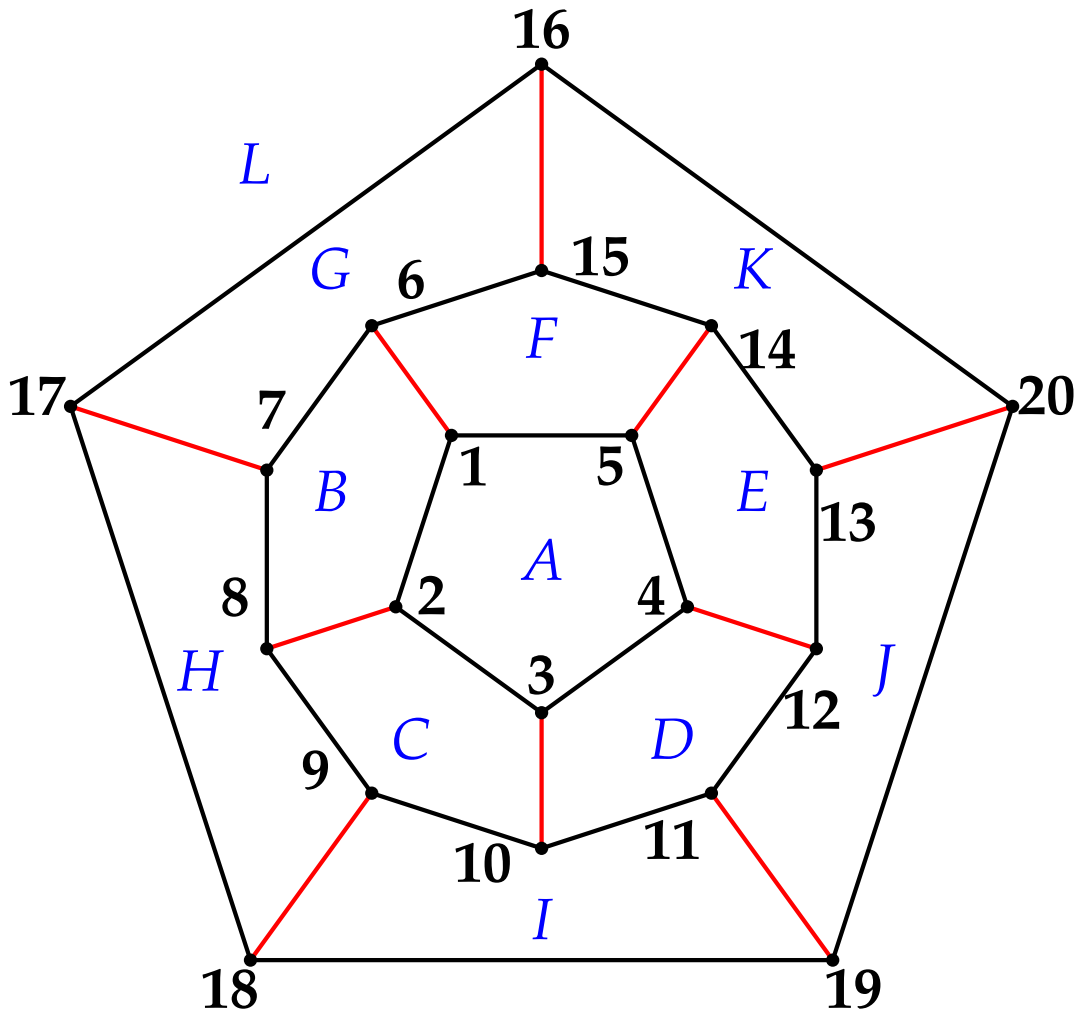

The Schlegel diagram of the regular dodecahedron is shown in Figure \ref{fig:sch-dod}.
We cut along the ten red edges
\begin{align}\label{eq:dod-cuts}
    \{1,6\},\ \{2,8\},\ \{3,10\},\ \{4,12\},\ \{5,14\},\
    \{7,17\},\ \{9,18\},\ \{11,19\},\ \{13,20\},\ \{15,16\},
\end{align}
 to glue two copies and obtain the branched double cover $\sigp$, which has genus $9$ by Riemann--Hurwitz. We distinguish the two pre-images of a face by $+$ and $-$ as before.

Let $\sigma_0$ be the rotation by $\pi$ around the axis through the midpoints of the edges $\{1,2\}$ and $\{19,20\}$. It maps vertices and faces according to the following:
\begin{itemize}
    \item Vertices: $(1\ 2)(3\ 6)(4\ 7)(5\ 8)(9\ 14)(10\ 15)(11\ 16)(12\ 17)(13\ 18)(19\ 20)$;
    \item Faces: $(A\ B)(C\ F)(D\ G)(E\ H)(I\ K)(J\ L)$.
\end{itemize}
Let $\sigma_1$ denote the rotation by $2\pi/3$ around the axis through $1$ and $19$. It maps vertices and faces according to the following:
\begin{itemize}
    \item Vertices: $(2\ 6\ 5)(3\ 7\ 14)(4\ 8\ 15)(9\ 16\ 12)(10\ 17\ 13)(11\ 18\ 20)$;
    \item Faces: $(A\ B\ F)(C\ G\ E)(D\ H\ K)(I\ L\ J)$.
\end{itemize}
Let $\tau$ denote the antipodal map. It maps vertices and faces according to the following:
\begin{itemize}
    \item Vertices: $(1\ 19)(2\ 20)(3\ 16)(4\ 17)(5\ 18)(6\ 11)(7\ 12)(8\ 13)(9\ 14)(10\ 15)$;
    \item Faces: $(A\ L)(B\ J)(C\ K)(D\ G)(E\ H)(F\ I)$.
\end{itemize}
The automorphism group of the dodecahedron is again isomorphic to $\mathbb{Z}_2\times \mathfrak{A}_5$, where $\mathbb{Z}_2$ is generated by the antipodal map $\tau$ and $\mathfrak{A}_5$ consists of the rotations. Since three faces meet at each vertex of the dodecahedron and each face is a pentagon, the roles of the exponents $3$ and $5$ in \eqref{eq:alt5} are exchanged, and $\mathfrak{A}_5$ is presented as
\begin{equation}\label{eq:alt5-dual}
    \mathfrak{A}_5
    \cong \langle \sigma_1, \sigma_0 \mid \sigma_1^3 = \sigma_0^2 = (\sigma_1\sigma_0)^5 = 1 \rangle.
\end{equation}

We define an automorphism $\tilde\sigma_0$ of $\sigp$, which will be a lift of $\sigma_0$, as follows:
\begin{equation*}
    (A^\pm\ B^\mp)(C^\pm\ F^\pm)(D^\pm\ G^\mp)(E^\pm\ H^\mp)(I^\pm\ K^\pm)(J^\pm\ L^\mp).
\end{equation*}
We define an automorphism $\tilde\sigma_1$ of $\sigp$, which will be a lift of $\sigma_1$, as follows:
\begin{equation*}
    (A^\pm\ B^\mp\ F^\mp)(C^\pm\ G^\mp\ E^\pm)(D^\pm\ H^\mp\ K^\mp)(I^\pm\ L^\mp\ J^\pm).
\end{equation*}
We define an automorphism $\tilde\tau$ of $\sigp$, which will be a lift of $\tau$, as follows:
\begin{equation*}
    (A^\pm\ L^\pm)(B^\pm\ J^\pm)(C^\pm\ K^\pm)(D^\pm\ G^\pm)(E^\pm\ H^\pm)(F^\pm\ I^\pm).
\end{equation*}
As before, one checks edge by edge that $\tilde\sigma_0$, $\tilde\sigma_1$, and $\tilde\tau$ are continuous. Direct calculations show that $\tilde\tau$ commutes with $\tilde\sigma_0$ and $\tilde\sigma_1$, and that $\tilde\sigma_0$ and $\tilde\sigma_1$ satisfy the same relations as in \eqref{eq:alt5-dual}: $\tilde\sigma_1^3=\tilde\sigma_0^2=(\tilde\sigma_1\tilde\sigma_0)^5=1$. These relations, and the continuity of the three lifts, are verified in Appendix \ref{app:dodecahedral-verification}.

As before, we denote the sheet-changing involution by $\iota$. Then, we have shown the following.

\begin{lem}\label{lem:split-dod}
    The exact sequence \eqref{eq:ses-aut} splits for the dodecahedral configuration, where $G\cong \mathbb{Z}_2\times \mathfrak{A}_5$.
\end{lem}

\begin{figure}[h]
\centering
\begin{tikzpicture}[scale=1]
  \coordinate (1) at (1.6180,-1.1756);
  \coordinate (2) at (1.6180,1.1756);
  \coordinate (3) at (-0.6180,1.9021);
  \coordinate (4) at (-2.0,0);
  \coordinate (5) at (-0.6180,-1.9021);
  \coordinate (c) at (0,0);
  \coordinate (m1) at (1.6180,0);
  \coordinate (m2) at ($ (5)!0.5!(1) $);
  \coordinate (m3) at ($ (2)!0.5!(3) $);
  \coordinate (m4) at ($ (3)!0.5!(4) $);
  \coordinate (m5) at ($ (4)!0.5!(5) $);

  \coordinate (cB) at (3.2361,0);
  \coordinate (b3) at (3.8541,1.9021);
  \coordinate (b4) at (5.2361,0);
  \coordinate (b5) at (3.8541,-1.9021);

  \fill[red!20]    (c)--(1)--(m1)--cycle;   
  \fill[blue!16]   (c)--(1)--(m2)--cycle;   
  \fill[green!18]  (c)--(2)--(m1)--cycle;   
  \fill[orange!22] (cB)--(1)--(m1)--cycle;  

  \draw[thick] (2)--(b3)--(b4)--(b5)--(1);
  \draw[gray!60,dashed] (cB)--(1) (cB)--(2) (cB)--(m1)
        (cB)--(b3) (cB)--(b4) (cB)--(b5);
  \draw[dashed,gray] (c)--(2) (c)--(3) (c)--(4) (c)--(5);
  \draw[dashed,gray] (c)--(m2) (c)--(m3) (c)--(m4) (c)--(m5);
  \draw[thick] (1)--(2)--(3)--(4)--(5)--cycle;

  \draw[very thick,red!80!black] (c)--(1);
  \draw[very thick,red!80!black] (c)--(m1);
  \draw[very thick,red!80!black] (1)--(m1);
  \node[red!80!black,font=\small, fill=white, inner sep=1pt] at (0.60,-0.75) {I};
  \node[red!80!black,font=\small, fill=white, inner sep=1pt] at (0.80,0.18) {II};
  \node[red!80!black,font=\small, fill=white, inner sep=1pt] at (1.87,-0.59) {III};

  \node[right=1pt] at (1) {$1$};
  \node[right=1pt] at (2) {$2$};
  \node[above]     at (3) {$3$};
  \node[left]      at (4) {$4$};
  \node[below]     at (5) {$5$};
  \fill (c) circle (1.1pt); \fill (cB) circle (1.1pt); \fill (m1) circle (1.1pt);

  \node[font=\small] at (0.9,-0.42) {$\Omega$};
  \node[font=\small] at (0.35,-1) {$\Omega_1$};
  \node[font=\small] at (0.9,0.42) {$\Omega_2$};
  \node[font=\small] at (2.4,-0.42) {$\Omega_3$};
  \node at (-1.2,0) {$A^+$};
  \node at (4.4,0) {$B^+$};
\end{tikzpicture}
\caption{The fundamental domain in the dodecahedral case, together with its translate $\Omega_3$ across edge III, where $\Omega_3$ lies in the neighboring face $B^+$.}
\label{fig:fun-dod}
\end{figure}
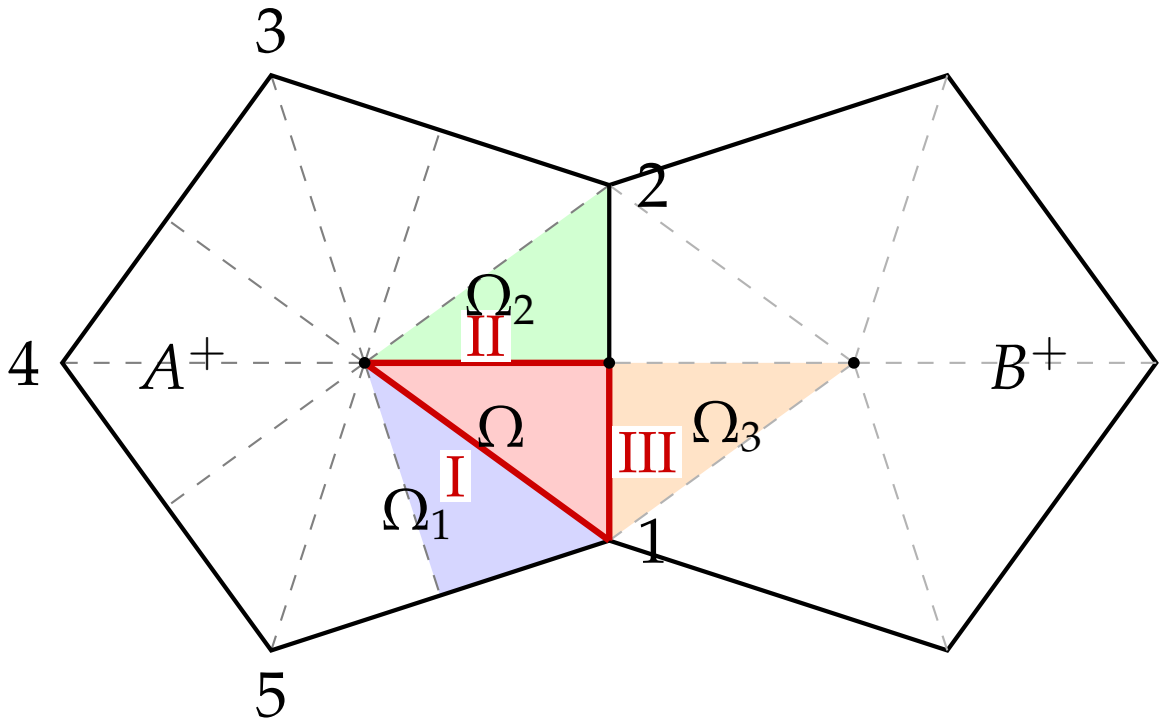

Let $\Omega$ be the triangle inside $A^+$ bounded by the barycenter of $A^+$, the vertex $1$, and the midpoint of the edge $(1,2)$, with edges labeled I to III as in Figure \ref{fig:fun-dod}. The barycentric subdivision divides each pentagon into $10$ triangles, so $\sigp$ is tiled by $12\cdot 10\cdot 2=240$ such triangles, and $\hat G$, of order $240$, permutes them simply transitively; thus $\Omega$ is a fundamental domain.

As pictured in Figure \ref{fig:fun-dod}, set $\tilde R:=\tilde\tau\,\tilde\sigma_1\tilde\sigma_0\,\tilde\sigma_1^{-1}\tilde\sigma_0\,\tilde\sigma_1\tilde\sigma_0\,\tilde\sigma_1^{-1}\tilde\sigma_0\,\tilde\sigma_1\tilde\sigma_0$.
Then $\tilde R$ sends $\Omega$ to $\Omega_3$, the translate of $\Omega$ across edge III lying in the neighboring face $B^+$; the element $\iota\,\tilde\sigma_1^{-1}\tilde R$ sends $\Omega$ to $\Omega_1$; and $\iota\,\tilde\sigma_0\tilde R$ sends $\Omega$ to $\Omega_2$. These identifications are verified step by step in Appendix \ref{app:dodecahedral-verification} (Table \ref{tab:dod-traces}).

Consider the boundary conditions:
\begin{equation*}
\begin{cases}
      f=0 & \text{on I and II }  \\
      \partial_n f=0   & \text{on III } \\
\end{cases}
\end{equation*}
Then, we can extend any solution $f$ of the equation \eqref{eq:helmholtz} on $\Omega$ to an odd function $\tilde f$ on $\sigp$, which also solves the equation.
We again have the expansion \eqref{eq:loc-exp}.
Let $\sigma_l$ denote the rotation by $2\pi/3$ around the vertex $p_l$, and let $\tilde\sigma_l\in\hat G$ be its lift fixing the branch point over $p_l$ via the splitting (Lemma \ref{lem:split-dod}); for the vertex $1$ this lift is $\tilde\sigma_1$ itself. The automorphism $\tilde\sigma_l$ acts on the local coordinate $w_l$ by $e^{4\pi i/3}$, i.e.,\ as the rotation by $4\pi/3$. Then,
\begin{align*}
    \tilde\sigma_l.\tilde f(w_l,\Bar{w}_l)=a_l(e^{4\pi i/3}w_l)^{2n_l+1}+b_l(e^{-4\pi i/3}\Bar{w}_l)^{2n_l+1}+O(|w_l|^{2n_l+3}).
\end{align*}
As before, $\tilde\sigma_l.\tilde f=\tilde f$, so $2(2n_l+1)\equiv 0 \mod 3$, for $l=1,\dots,20$; since $\gcd(2,3)=1$, this is equivalent to $2n_l+1\equiv 0\mod 3$. In particular, $n_l\geq 1$ and $\tilde f$ is critical.
Thus, we have proven Theorem \ref{thm:main-eigenval} in the dodecahedral case.

The eigensections constructed above are invariant under the action of $G\cong \mathbb{Z}_2\times\mathfrak{A}_5$.

\section{Constraints on critical configurations and eigensections}\label{sec:constraints}
In this section, we prove some constraints on critical eigensections and configurations, exploiting a key algebraic identity from \cite{chen2024existence}. 

Let $(x_1,x_2,x_3)$ be the Euclidean coordinates for $\mathbb{R}^3\supset S^2$. 
We have the following vector fields, which were introduced in \cite[(2.23)]{TaubesWu24}:
\begin{align*}
    L_1=x_2\frac{\partial}{\partial x_3}-x_3\frac{\partial}{\partial x_2}, \quad L_2=x_3\frac{\partial}{\partial x_1}-x_1\frac{\partial}{\partial x_3}, \quad \mbox{and } L_3=x_1\frac{\partial}{\partial x_2}-x_2\frac{\partial}{\partial x_1}.
\end{align*}
We also review their complexified versions, following \cite{chen2024existence}: Letting $\rooti=\sqrt{-1}$, 
\begin{align*}
    J_j=-\rooti L_j, \quad j=1,2,3.
\end{align*}
Let $z=\frac{x_1+\rooti x_2}{1-x_3}$ denote the coordinate near $(0,0,-1)\in S^2$ given by the stereographic projection from the north pole $(0,0,1)$. 
For a point $p\in \fp$ that is not the south pole, express it as $(x_1,x_2,x_3)=(\sin \theta\cos \phi, \sin \theta\sin \phi,\cos\theta)$ in terms of the spherical coordinates $(\theta,\phi)$ of Section \ref{sec:spherical-coords}. 
Let $A_p\in \SO(3)$ denote the following matrix, which sends $p$ to $(0,0,-1)$:
\begin{align*}
    \begin{pmatrix}
        -\cos \theta & 0 & \sin \theta\\
        0 & 1 & 0\\
        -\sin \theta & 0 & -\cos \theta
    \end{pmatrix}
        \begin{pmatrix}
        \cos \phi & \sin \phi & 0 \\
        -\sin \phi & \cos\phi & 0\\
        0 & 0 & 1
    \end{pmatrix}.
\end{align*}
Let $z_p=A_p^* z$ denote the complex coordinate near $p$. 
Define
\begin{align*}
    L_j^p=(A_p)^{-1}_*L_j\quad \mbox{and}\quad J_j^p=-\rooti L_j^p, \quad\mbox{for } j=1,2,3.
\end{align*}

\begin{prop}[Chen--He, \text{\cite[Prop. 4.3]{chen2024existence}}]\label{prop:jq}
    Let $f$ be an eigensection of $\ip$. For $p\in \mathfrak{p}$, let $n=\fn_p(f)$. Then, $\fn_p(J^p_1(f))=\fn_p(J^p_2(f))=n-1$ and $\fn_p(J^p_3(f))=n$. Suppose $q\not= \pm p$ and $q$ is neither the north pole nor the south pole. Then $J_j^q(f)\not=0$ and $\fn_p(J^q_j(f))=n-1$ for $j=1,2,3$.
\end{prop}

\begin{lem}[Chen--He, \text{\cite[Lem. 4.7]{chen2024existence}}]\label{lem:constraint-lead}
    Let $f$ be a critical eigensection with expansion $f(z,\bar{z})=a_pz_p^{3/2}+b_p\bar{z}_p^{3/2}+O(r^{5/2})$ near each $p\in \fp$ with $\fn_p(f)=1$, and $a_p=b_p=0$ at any $p$ with $\fn_p(f)>1$.
    Assume that $V_l$, $l=1,2,3$, are vector fields that commute with the Laplacian $\Delta$. Then, 
    \begin{align*}
        \sum_{p\in \fp}\left( a_p^2\prod_{l=1}^3(V_lz_p)+b_p^2\prod_{l=1}^3(V_l\bar{z}_p)\right)(p)=0.
    \end{align*}
\end{lem}

By \cite[Lem. 4.2]{chen2024existence}, we have
\begin{align*}
\begin{pmatrix} J_1 \\ J_2 \\ J_3 \end{pmatrix}
=&
\begin{pmatrix}
-\cos\theta\cos\phi & -\sin\phi & -\sin\theta\cos\phi \\
-\cos\theta\sin\phi & \cos\phi  & -\sin\theta\sin\phi \\
\sin\theta             & 0            & -\cos\theta
\end{pmatrix}
\begin{pmatrix} J_1^{p} \\ J_2^{p} \\ J_3^{p} \end{pmatrix}\quad\text{and}\\
\begin{pmatrix} J_1^{p} \\ J_2^{p} \\ J_3^{p} \end{pmatrix}
=&
\begin{pmatrix}
-\cos\theta\cos\phi & -\cos\theta\sin\phi & \sin\theta \\
-\sin\phi           & \cos\phi            & 0 \\
-\sin\theta\cos\phi & -\sin\theta\sin\phi & -\cos\theta
\end{pmatrix}
\begin{pmatrix} J_1 \\ J_2 \\ J_3 \end{pmatrix}.
\end{align*}
Let $A(\theta,\phi)$ denote the first $3\times 3$ matrix. The second one is the transpose.

Suppose $p_j$ is another point on the sphere with spherical coordinates $(\theta_j,\phi_j)$. We calculate $J_3^pz_{p_j}(p_j)$. 
Let $\Vec{J}^p=(J^p_1, J^p_2, J^p_3)^T$. Then $\Vec{J}^p=A(\theta,\phi)^T A(\theta_j,\phi_j)\Vec{J}^{p_j}$.
Notice that $(\Vec{J}^{p_j}z_{p_j})(p_j)=(1/2, \rooti/2, 0)^T$ \cite[(7) \& p.~13]{chen2024existence}.
Therefore,
\begin{equation}\label{eq:j3z}
    (J_3^pz_{p_j})(p_j)=\frac{1}{2}B_1(\theta,\phi,\theta_j,\phi_j)+\frac{\rooti}{2}B_2(\theta,\phi,\theta_j,\phi_j),
\end{equation}
where 
\begin{align*}
B_1(\theta,\phi,\theta_j,\phi_j)&=
\sin \theta \cos \theta_j \cos(\phi -\phi_j)
- \cos \theta \sin \theta_j\quad \text{and}
\\
B_2(\theta,\phi,\theta_j,\phi_j)& =\sin \theta \sin (\phi_j-\phi)
\end{align*}
are real-valued functions.
Let 
\begin{align*}
    u_j &= (\cos\theta_j\cos\phi_j,\ \cos\theta_j\sin\phi_j,\ -\sin\theta_j), \\
    w_j &= (\sin\phi_j,\ -\cos\phi_j,\ 0).
\end{align*}
Then, 
\begin{equation*}
    B_1(\theta,\phi,\theta_j,\phi_j)=\langle q, u_j\rangle\quad\text{and}\quad
    B_2(\theta,\phi,\theta_j,\phi_j)=\langle q, w_j\rangle,
\end{equation*}
where $q=(\sin\theta\cos\phi,\sin\theta\sin\phi,\cos\theta)$.
This will be convenient later.
Similarly,
\begin{equation*}
    (J_3^p \bar{z}_{p_j})(p_j)=-\frac{1}{2}B_1(\theta,\phi,\theta_j,\phi_j)+\frac{\rooti}{2}B_2(\theta,\phi,\theta_j,\phi_j).
\end{equation*}
Notice that 
\begin{equation}\label{eq:jconjugate}
    (J_3^pz_{p_j})(p_j)=-\overline{J_3^p \bar{z}_{p_j}(p_j)}.
\end{equation}

Now we prove Theorem \ref{thm:all-antipodal}.

\begin{proof}Without loss of generality, we assume that no $p_i$ is the north pole or the south pole, and we denote the spherical coordinates of $p_i$ by $(\theta_i,\phi_i)$. We can further assume that 
\begin{equation}\label{eq:antipodal}
    \theta_{2k-1}=\pi-\theta_{2k}\quad \text{and}\quad
    \phi_{2k-1}+\pi=\phi_{2k}.
\end{equation}
Let $V_1=J_3^{p_1}$, $V_2=J_3^{p_3}$, and $V_3=J_3^q$, where $q$ is away from $\fp$ and the north and south poles, and has spherical coordinates $(\theta,\phi)$.
 Then $V_1(z_{p_1})(p_1)=V_1(z_{p_2})(p_2)=V_2(z_{p_3})(p_3)=V_2(z_{p_4})(p_4)=0$. 
 Lemma \ref{lem:constraint-lead} implies that 
    \begin{align*}
        \sum_{j= 5}^6\left( a_j^2\prod_{l=1}^3(V_lz_{p_j})+b_j^2\prod_{l=1}^3(V_l\bar{z}_{p_j})\right)(p_j)=0.
    \end{align*}
According to (\ref{eq:j3z}, \ref{eq:antipodal}), $V_lz_{p_{2k}}(p_{2k})=\overline{V_lz_{p_{2k-1}}(p_{2k-1})}$.
So, combined with \eqref{eq:jconjugate}, we can rewrite the equality above as 
\begin{align*}
    &\left( a_5^2\prod_{l=1}^3(V_lz_{p_5})-b_5^2\overline{\prod_{l=1}^3(V_l{z}_{p_5})}\right)(p_5)+\left(a_6^2\overline{\prod_{l=1}^3(V_lz_{p_5})}-b_6^2\prod_{l=1}^3(V_l{z}_{p_5})\right)(p_5)\\
    =&(a_5^2-b_6^2)\prod_{l=1}^2(V_lz_{p_5})(p_5)\left(\frac{1}{2}\langle q, u_5\rangle+\frac{\rooti}{2}\langle q,w_5\rangle\right)+(a_6^2-b_5^2)\overline{\prod_{l=1}^2(V_lz_{p_5})(p_5)}\left(\frac{1}{2}\langle q, u_5\rangle-\frac{\rooti}{2}\langle q,w_5\rangle\right)\\
    =&    0.
\end{align*}
By varying $q$, we get three independent equations. 
Therefore, 
\begin{equation*}
    (a_5^2-b_6^2)\prod_{l=1}^2(V_lz_{p_5})(p_5)=(a_6^2-b_5^2)\overline{\prod_{l=1}^2(V_lz_{p_5})(p_5)}=0.
\end{equation*}
This can happen only when $a_5^2=b_6^2$ and $a_6^2=b_5^2$.
We can show other equalities in a similar way.
\end{proof}

\appendix
\section{Verification for the cubic configuration}\label{app:cubic-verification}

This appendix records the verification of the group-theoretic claims made for the cubic configuration: that $\tilde\sigma_0,\tilde\sigma_1,\tilde\tau$ satisfy the relations of \eqref{eq:s4-pres}, and the identifications in \eqref{eq:cube-w1}--\eqref{eq:cube-w3} of the elements carrying $\Omega$ to the three adjacent chambers of Figure \ref{fig:fun}. A signed cycle $(X_1^{\pm}X_2^{\mp}\cdots)$ abbreviates the two ordinary cycles obtained by resolving every $\pm$ as $+$ and every $\mp$ as $-$, and then again with the two signs interchanged; e.g.,\ $(A^{\pm}D^{\mp})$ denotes $A^+\!\leftrightarrow\! D^-$ and $A^-\!\leftrightarrow\! D^+$. The same conventions are used in Appendices \ref{app:icosahedral-verification} and \ref{app:dodecahedral-verification}.


\subsection{Continuity of the lifts}
A lift is well defined precisely when it is continuous across every edge of $\sigp$. Recall that $X^+$ is glued to $Y^+$ along an edge $e=X\cap Y$ when $e$ is not a cut, and to $Y^-$ when $e$ is a cut; a lift is continuous exactly when it carries such glued pairs to glued pairs. Since $\iota$ is central, it suffices to check one glued pair for each edge. The continuity is verified in Table \ref{tab:cube-continuity}.

\begin{table}[h]\centering\footnotesize
\begin{tabular}{ccccc}
\toprule
edge & glued pair & $\tilde\sigma_0$ & $\tilde\sigma_1$ & $\tilde\tau$\\
\midrule
$AB$ & $A^{+}\,B^{+}$ & $D^{-}\,F^{-}$ & $C^{+}\,A^{-}$ & $F^{+}\,D^{+}$\\
$AC^{*}$ & $A^{+}\,C^{-}$ & $D^{-}\,C^{-}$ & $C^{+}\,B^{+}$ & $F^{+}\,E^{-}$\\
$AD$ & $A^{+}\,D^{+}$ & $D^{-}\,A^{-}$ & $C^{+}\,F^{-}$ & $F^{+}\,B^{+}$\\
$AE^{*}$ & $A^{+}\,E^{-}$ & $D^{-}\,E^{-}$ & $C^{+}\,D^{+}$ & $F^{+}\,C^{-}$\\
$BC$ & $B^{+}\,C^{+}$ & $F^{-}\,C^{+}$ & $A^{-}\,B^{-}$ & $D^{+}\,E^{+}$\\
$BE$ & $B^{+}\,E^{+}$ & $F^{-}\,E^{+}$ & $A^{-}\,D^{-}$ & $D^{+}\,C^{+}$\\
$BF$ & $B^{+}\,F^{+}$ & $F^{-}\,B^{-}$ & $A^{-}\,E^{+}$ & $D^{+}\,A^{+}$\\
$CD$ & $C^{+}\,D^{+}$ & $C^{+}\,A^{-}$ & $B^{-}\,F^{-}$ & $E^{+}\,B^{+}$\\
$CF^{*}$ & $C^{+}\,F^{-}$ & $C^{+}\,B^{+}$ & $B^{-}\,E^{-}$ & $E^{+}\,A^{-}$\\
$DE$ & $D^{+}\,E^{+}$ & $A^{-}\,E^{+}$ & $F^{-}\,D^{-}$ & $B^{+}\,C^{+}$\\
$DF$ & $D^{+}\,F^{+}$ & $A^{-}\,B^{-}$ & $F^{-}\,E^{+}$ & $B^{+}\,A^{+}$\\
$EF^{*}$ & $E^{+}\,F^{-}$ & $E^{+}\,B^{+}$ & $D^{-}\,E^{-}$ & $C^{+}\,A^{-}$\\
\bottomrule
\end{tabular}
\caption{Continuity of the lifts in the cubic case. Each row is one of the twelve edges of the cube; stars mark the four cuts. The second column gives the pair of faces of $\sigp$ glued along that edge, and the remaining columns give its image under each lift, which is again such a glued pair.}\label{tab:cube-continuity}
\end{table}

\subsection{The relations}
The orders of $\tilde\sigma_0$, $\tilde\sigma_1$, and $\tilde\tau$ are immediate from the cycle forms given in the proof of Lemma \ref{lem:cube-split}: on the twelve symbols $A^{\pm},\dots,F^{\pm}$ these are products of disjoint cycles of lengths $2$, $3$, and $2$ respectively, so $\tilde\sigma_0^2=\tilde\sigma_1^3=\tilde\tau^2=1$. Only the product $\tilde\sigma_0\tilde\sigma_1^{2}$ requires a separate computation; it is
\[
\tilde\sigma_0\tilde\sigma_1^{2}=(A^+\,F^+)\,(A^-\,F^-)\,(B^+\,C^-\,D^+\,E^-)\,(B^-\,C^+\,D^-\,E^+),
\]
a product of disjoint cycles of lengths $2$ and $4$, so $(\tilde\sigma_0\tilde\sigma_1^{2})^4=1$. Table \ref{tab:cube-commut} compares $\tilde\tau\tilde\sigma_i$ with $\tilde\sigma_i\tilde\tau$.
\begin{table}[h]\centering\footnotesize
\setlength{\tabcolsep}{2.5pt}
\begin{tabular}{l|cccccc}
\toprule
$X$ & $A^{+}$ & $B^{+}$ & $C^{+}$ & $D^{+}$ & $E^{+}$ & $F^{+}$\\
\midrule
$\tilde\tau\tilde\sigma_0$ & $B^{-}$ & $A^{-}$ & $E^{+}$ & $F^{-}$ & $C^{+}$ & $D^{-}$\\
$\tilde\sigma_0\tilde\tau$ & $B^{-}$ & $A^{-}$ & $E^{+}$ & $F^{-}$ & $C^{+}$ & $D^{-}$\\
$\tilde\tau\tilde\sigma_1$ & $E^{+}$ & $F^{-}$ & $D^{-}$ & $A^{-}$ & $B^{-}$ & $C^{+}$\\
$\tilde\sigma_1\tilde\tau$ & $E^{+}$ & $F^{-}$ & $D^{-}$ & $A^{-}$ & $B^{-}$ & $C^{+}$\\
\bottomrule
\end{tabular}
\caption{Verification that $\tilde\tau$ commutes with $\tilde\sigma_0$ and $\tilde\sigma_1$ in the cubic case.}\label{tab:cube-commut}
\end{table}
Thus $\tilde\sigma_0^2=\tilde\sigma_1^3=(\tilde\sigma_0\tilde\sigma_1^{2})^4=\tilde\tau^2=1$ and $\tilde\tau$ commutes with $\tilde\sigma_0$ and $\tilde\sigma_1$, so $\tilde\sigma_0,\tilde\sigma_1$ satisfy the defining relations \eqref{eq:s4-pres} of $\mathfrak{S}_4$ and $\tilde\tau$ is a central involution commuting with both, which is what Lemma \ref{lem:cube-split} requires. 

\subsection{The elements carrying $\Omega$ to $\Omega_1,\Omega_2,\Omega_3$}\label{subsect:trans}
Write $(F^{s};v,w)$ for the triangle of the barycentric subdivision of the face $F$ on the sheet $s$ bounded by the barycenter of $F$, the vertex $v$, and the midpoint of the edge $(v,w)$. There are $6\cdot 8\cdot 2=96$ such chambers, and $\hat G$ permutes them simply transitively, which is the tiling claim used in Section \ref{sec:crit-eigenval}. Reading off Figure \ref{fig:fun},
\[
\Omega=(A^{+};1,4),\qquad \Omega_1=(A^{+};4,1),\qquad \Omega_2=(B^{+};1,4),\qquad \Omega_3=(A^{+};1,3),
\]
the sheet of $\Omega_2$ being $+$ because the edge $(1,4)$ is not among the four cuts $(1,3)$, $(2,7)$, $(4,5)$, and $(6,8)$ of Figure \ref{fig:two-cube}. By simple transitivity there is exactly one element of $\hat G$ carrying $\Omega$ to each of these; an exhaustive search returns \eqref{eq:cube-w1}--\eqref{eq:cube-w3}, and Table \ref{tab:cube-traces} records the intermediate chamber after each generator, so that each identification can be checked by hand against the face permutations of Lemma \ref{lem:cube-split}.

\begin{table}[h]\centering
\begin{tabular}{clll}
\toprule
Step & \multicolumn{1}{c}{$\Omega\to\Omega_1$} & \multicolumn{1}{c}{$\Omega\to\Omega_2$} & \multicolumn{1}{c}{$\Omega\to\Omega_3$}\\
\midrule
$0$ & $(A^{+};1,4)$ & $(A^{+};1,4)$ & $(A^{+};1,4)$\\
$1$ & $\tilde\sigma_1$: $(C^{+};1,3)$ & $\tilde\sigma_0$: $(D^{-};7,8)$ & $\tilde\sigma_0$: $(D^{-};7,8)$\\
$2$ & $\tilde\sigma_0$: $(C^{+};7,3)$ & $\tilde\sigma_1$: $(F^{+};6,8)$ & $\tilde\sigma_1^{-1}$: $(E^{+};5,8)$\\
$3$ & $\tilde\tau$: $(E^{+};4,6)$ & $\tilde\sigma_0$: $(B^{-};6,4)$ & $\tilde\sigma_0$: $(E^{+};5,4)$\\
$4$ & $\tilde\sigma_1^{-1}$: $(F^{+};2,7)$ & $\tilde\sigma_1^{-1}$: $(C^{+};7,2)$ & $\tilde\sigma_1$: $(D^{-};7,3)$\\
$5$ & $\tilde\sigma_0$: $(B^{-};2,1)$ & $\tilde\sigma_0$: $(C^{+};1,2)$ & $\tilde\sigma_0$: $(A^{+};1,3)$\\
$6$ & $\tilde\sigma_1$: $(A^{+};4,1)$ & $\tilde\sigma_1$: $(B^{-};1,4)$ & \\
$7$ &  & $\iota$: $(B^{+};1,4)$ & \\
\bottomrule
\end{tabular}
\caption{Step-by-step images of $\Omega$ in the cubic case, generators applied top to bottom.}\label{tab:cube-traces}
\end{table}

\section{Verification for the icosahedral configuration}\label{app:icosahedral-verification}

This appendix records the verification of the group-theoretic claims made in Section \ref{sec:crit-eigenval} for the icosahedral configuration: that $\tilde\sigma_0,\tilde\sigma_1,\tilde\tau$ satisfy the relations of \eqref{eq:alt5}, and the identification of the elements of $\hat G$ carrying the fundamental domain $\Omega$ to the three adjacent regions $\Omega_1,\Omega_2,\Omega_3$ of Figure \ref{fig:fun-ico}.


\subsection{Continuity of the lifts}
The continuity is verified in Table \ref{tab:ico-continuity}, one glued pair for each of the thirty edges.

\begin{table}[h]\centering\footnotesize
\begin{tabular}{ccccc|ccccc}
\toprule
edge & glued pair & $\tilde\sigma_0$ & $\tilde\sigma_1$ & $\tilde\tau$ & edge & glued pair & $\tilde\sigma_0$ & $\tilde\sigma_1$ & $\tilde\tau$\\
\midrule
$AB$ & $A^{+}\,B^{+}$ & $E^{+}\,J^{+}$ & $B^{-}\,C^{-}$ & $T^{+}\,P^{+}$ & $HO$ & $H^{+}\,O^{+}$ & $Q^{+}\,R^{+}$ & $I^{-}\,K^{-}$ & $L^{+}\,F^{+}$\\
$AE^{*}$ & $A^{+}\,E^{-}$ & $E^{+}\,A^{-}$ & $B^{-}\,A^{-}$ & $T^{+}\,S^{-}$ & $IK$ & $I^{+}\,K^{+}$ & $M^{-}\,G^{-}$ & $J^{-}\,L^{-}$ & $M^{+}\,G^{+}$\\
$AF$ & $A^{+}\,F^{+}$ & $E^{+}\,D^{+}$ & $B^{-}\,G^{-}$ & $T^{+}\,O^{+}$ & $IO^{*}$ & $I^{+}\,O^{-}$ & $M^{-}\,R^{-}$ & $J^{-}\,K^{+}$ & $M^{+}\,F^{-}$\\
$BC$ & $B^{+}\,C^{+}$ & $J^{+}\,L^{+}$ & $C^{-}\,D^{-}$ & $P^{+}\,Q^{+}$ & $JK^{*}$ & $J^{+}\,K^{-}$ & $B^{+}\,G^{+}$ & $F^{+}\,L^{+}$ & $N^{+}\,G^{-}$\\
$BG$ & $B^{+}\,G^{+}$ & $J^{+}\,K^{-}$ & $C^{-}\,H^{-}$ & $P^{+}\,K^{+}$ & $JL$ & $J^{+}\,L^{+}$ & $B^{+}\,C^{+}$ & $F^{+}\,M^{-}$ & $N^{+}\,H^{+}$\\
$CD$ & $C^{+}\,D^{+}$ & $L^{+}\,F^{+}$ & $D^{-}\,E^{-}$ & $Q^{+}\,R^{+}$ & $KP$ & $K^{+}\,P^{+}$ & $G^{-}\,N^{+}$ & $L^{-}\,Q^{-}$ & $G^{+}\,B^{+}$\\
$CH$ & $C^{+}\,H^{+}$ & $L^{+}\,Q^{+}$ & $D^{-}\,I^{-}$ & $Q^{+}\,L^{+}$ & $LQ$ & $L^{+}\,Q^{+}$ & $C^{+}\,H^{+}$ & $M^{-}\,R^{-}$ & $H^{+}\,C^{+}$\\
$DE$ & $D^{+}\,E^{+}$ & $F^{+}\,A^{+}$ & $E^{-}\,A^{+}$ & $R^{+}\,S^{+}$ & $MR$ & $M^{+}\,R^{+}$ & $I^{-}\,O^{+}$ & $N^{-}\,S^{-}$ & $I^{+}\,D^{+}$\\
$DI$ & $D^{+}\,I^{+}$ & $F^{+}\,M^{-}$ & $E^{-}\,J^{-}$ & $R^{+}\,M^{+}$ & $NS$ & $N^{+}\,S^{+}$ & $P^{+}\,T^{+}$ & $O^{+}\,T^{+}$ & $J^{+}\,E^{+}$\\
$EJ$ & $E^{+}\,J^{+}$ & $A^{+}\,B^{+}$ & $A^{+}\,F^{+}$ & $S^{+}\,N^{+}$ & $OT$ & $O^{+}\,T^{+}$ & $R^{+}\,S^{+}$ & $K^{-}\,P^{-}$ & $F^{+}\,A^{+}$\\
$FL$ & $F^{+}\,L^{+}$ & $D^{+}\,C^{+}$ & $G^{-}\,M^{-}$ & $O^{+}\,H^{+}$ & $PQ$ & $P^{+}\,Q^{+}$ & $N^{+}\,H^{+}$ & $Q^{-}\,R^{-}$ & $B^{+}\,C^{+}$\\
$FM^{*}$ & $F^{+}\,M^{-}$ & $D^{+}\,I^{+}$ & $G^{-}\,N^{+}$ & $O^{+}\,I^{-}$ & $PT$ & $P^{+}\,T^{+}$ & $N^{+}\,S^{+}$ & $Q^{-}\,P^{-}$ & $B^{+}\,A^{+}$\\
$GM$ & $G^{+}\,M^{+}$ & $K^{-}\,I^{-}$ & $H^{-}\,N^{-}$ & $K^{+}\,I^{+}$ & $QR$ & $Q^{+}\,R^{+}$ & $H^{+}\,O^{+}$ & $R^{-}\,S^{-}$ & $C^{+}\,D^{+}$\\
$GN^{*}$ & $G^{+}\,N^{-}$ & $K^{-}\,P^{-}$ & $H^{-}\,O^{-}$ & $K^{+}\,J^{-}$ & $RS$ & $R^{+}\,S^{+}$ & $O^{+}\,T^{+}$ & $S^{-}\,T^{+}$ & $D^{+}\,E^{+}$\\
$HN$ & $H^{+}\,N^{+}$ & $Q^{+}\,P^{+}$ & $I^{-}\,O^{+}$ & $L^{+}\,J^{+}$ & $ST^{*}$ & $S^{+}\,T^{-}$ & $T^{+}\,S^{-}$ & $T^{+}\,P^{+}$ & $E^{+}\,A^{-}$\\
\bottomrule
\end{tabular}
\caption{Continuity of the lifts in the icosahedral case. Each row is one of the thirty edges; stars mark the six cuts.}\label{tab:ico-continuity}
\end{table}

\subsection{The relations}
The orders of $\tilde\sigma_0$, $\tilde\sigma_1$, and $\tilde\tau$ are immediate from the cycle forms given in Section \ref{sec:crit-eigenval}: on the forty symbols $A^{\pm},\dots,T^{\pm}$ these are products of disjoint cycles of lengths $2$, $5$, and $2$ respectively, so $\tilde\sigma_0^2=\tilde\sigma_1^5=\tilde\tau^2=1$. Only the product $\tilde\sigma_1\tilde\sigma_0$ requires a separate computation; it is
\begin{align*}
\tilde\sigma_1\tilde\sigma_0 &= (B^+\,F^+\,E^-)\,(B^-\,F^-\,E^+)\,(C^+\,M^-\,J^-)\,(C^-\,M^+\,J^+)\\
&\quad (D^+\,G^-\,L^-)\,(D^-\,G^+\,L^+)\,(H^+\,R^-\,K^+)\,(H^-\,R^+\,K^-)\\
&\quad (I^+\,N^+\,Q^-)\,(I^-\,N^-\,Q^+)\,(O^+\,S^-\,P^+)\,(O^-\,S^+\,P^-),
\end{align*}
a product of twelve disjoint $3$-cycles fixing the four remaining symbols $A^{\pm}$ and $T^{\pm}$, so $(\tilde\sigma_1\tilde\sigma_0)^3=1$. Table \ref{tab:ico-commut} compares $\tilde\tau\tilde\sigma_i$ with $\tilde\sigma_i\tilde\tau$.
\begin{table}[h]\centering\scriptsize
\setlength{\tabcolsep}{2.5pt}
\begin{tabular}{l|cccccccccccccccccccc}
\toprule
$X$ & $A^{+}$ & $B^{+}$ & $C^{+}$ & $D^{+}$ & $E^{+}$ & $F^{+}$ & $G^{+}$ & $H^{+}$ & $I^{+}$ & $J^{+}$ & $K^{+}$ & $L^{+}$ & $M^{+}$ & $N^{+}$ & $O^{+}$ & $P^{+}$ & $Q^{+}$ & $R^{+}$ & $S^{+}$ & $T^{+}$\\
\midrule
$\tilde\tau\tilde\sigma_0$ & $S^{+}$ & $N^{+}$ & $H^{+}$ & $O^{+}$ & $T^{+}$ & $R^{+}$ & $G^{-}$ & $C^{+}$ & $I^{-}$ & $P^{+}$ & $K^{-}$ & $Q^{+}$ & $M^{-}$ & $B^{+}$ & $D^{+}$ & $J^{+}$ & $L^{+}$ & $F^{+}$ & $A^{+}$ & $E^{+}$\\
$\tilde\sigma_0\tilde\tau$ & $S^{+}$ & $N^{+}$ & $H^{+}$ & $O^{+}$ & $T^{+}$ & $R^{+}$ & $G^{-}$ & $C^{+}$ & $I^{-}$ & $P^{+}$ & $K^{-}$ & $Q^{+}$ & $M^{-}$ & $B^{+}$ & $D^{+}$ & $J^{+}$ & $L^{+}$ & $F^{+}$ & $A^{+}$ & $E^{+}$\\
$\tilde\tau\tilde\sigma_1$ & $P^{-}$ & $Q^{-}$ & $R^{-}$ & $S^{-}$ & $T^{+}$ & $K^{-}$ & $L^{-}$ & $M^{-}$ & $N^{-}$ & $O^{+}$ & $H^{-}$ & $I^{-}$ & $J^{-}$ & $F^{+}$ & $G^{-}$ & $C^{-}$ & $D^{-}$ & $E^{-}$ & $A^{+}$ & $B^{-}$\\
$\tilde\sigma_1\tilde\tau$ & $P^{-}$ & $Q^{-}$ & $R^{-}$ & $S^{-}$ & $T^{+}$ & $K^{-}$ & $L^{-}$ & $M^{-}$ & $N^{-}$ & $O^{+}$ & $H^{-}$ & $I^{-}$ & $J^{-}$ & $F^{+}$ & $G^{-}$ & $C^{-}$ & $D^{-}$ & $E^{-}$ & $A^{+}$ & $B^{-}$\\
\bottomrule
\end{tabular}
\caption{Verification that $\tilde\tau$ commutes with $\tilde\sigma_0$ and $\tilde\sigma_1$ in the icosahedral case.}\label{tab:ico-commut}
\end{table}
Thus $\tilde\sigma_0^2=\tilde\sigma_1^5=(\tilde\sigma_1\tilde\sigma_0)^3=\tilde\tau^2=1$ and $\tilde\tau$ commutes with $\tilde\sigma_0$ and $\tilde\sigma_1$, so $\tilde\sigma_0,\tilde\sigma_1$ satisfy the defining relations \eqref{eq:alt5} of $\mathfrak{A}_5$ and $\tilde\tau$ is a central involution commuting with both, which is what is needed for the splitting. 

\subsection{The elements carrying $\Omega$ to $\Omega_1,\Omega_2,\Omega_3$}
Write $(F^{s};v,w)$ for the sub-triangle of the face $F$ on the sheet $s\in\{+,-\}$ bounded by the barycenter of $F$, the vertex $v$, and the midpoint of the edge $(v,w)$. These $240$ triangles are the chambers of the barycentric subdivision of $\sigp$, and $\hat G$ permutes them. Reading off Figure \ref{fig:fun-ico},
\[
\Omega=(A^{+};1,3),\qquad \Omega_1=(A^{+};1,2),\qquad \Omega_2=(A^{+};3,1),\qquad \Omega_3=(B^{+};1,3).
\]
One verifies that $\hat G$ acts simply transitively on the $240$ chambers. In particular, the translates of $\Omega$ under $\hat G$ tile $\sigp$, and for each of $\Omega_1,\Omega_2,\Omega_3$ there is exactly one element of $\hat G$ carrying $\Omega$ onto it. An exhaustive search over $\hat G$ produces those three elements:
\begin{align}
    \Omega\longrightarrow\Omega_3:\qquad
      &\tilde R:=\tilde\sigma_0\,\tilde\sigma_1^{2}\,\tilde\sigma_0\,\tilde\sigma_1^{-2}\,\tilde\tau\,\tilde\sigma_0, \label{eq:R-ico}\\
    \Omega\longrightarrow\Omega_1:\qquad
      &\iota\,\tilde\sigma_1^{-1}\,\tilde R, \label{eq:R1-ico}\\
    \Omega\longrightarrow\Omega_2:\qquad
      &\iota\,\tilde\sigma_1^{-1}\,\tilde\sigma_0\,\tilde\sigma_1\,\tilde\sigma_0\,\tilde\sigma_1^{-1}\,\tilde\tau\,\tilde\sigma_0\,\tilde\sigma_1. \label{eq:R2-ico}
\end{align}
Table \ref{tab:ico-traces} records the intermediate chamber after each generator, so that each identification can be checked by hand against the face permutations of Section \ref{sec:crit-eigenval}.

\begin{table}[h]\centering\small
\begin{tabular}{clll}
\toprule
Step & \multicolumn{1}{c}{$\Omega\to\Omega_1$} & \multicolumn{1}{c}{$\Omega\to\Omega_2$} & \multicolumn{1}{c}{$\Omega\to\Omega_3$}\\
\midrule
$0$ & $(A^{+};1,3)$ & $(A^{+};1,3)$ & $(A^{+};1,3)$\\
$1$ & $\tilde\sigma_0$: $(E^{+};2,6)$ & $\tilde\sigma_1$: $(B^{-};1,4)$ & $\tilde\sigma_0$: $(E^{+};2,6)$\\
$2$ & $\tilde\tau$: $(S^{+};11,10)$ & $\tilde\sigma_0$: $(J^{-};2,8)$ & $\tilde\tau$: $(S^{+};11,10)$\\
$3$ & $\tilde\sigma_1^{-1}$: $(R^{-};10,9)$ & $\tilde\tau$: $(N^{-};11,4)$ & $\tilde\sigma_1^{-1}$: $(R^{-};10,9)$\\
$4$ & $\tilde\sigma_1^{-1}$: $(Q^{+};9,8)$ & $\tilde\sigma_1^{-1}$: $(M^{+};10,3)$ & $\tilde\sigma_1^{-1}$: $(Q^{+};9,8)$\\
$5$ & $\tilde\sigma_0$: $(H^{+};5,4)$ & $\tilde\sigma_0$: $(I^{-};7,6)$ & $\tilde\sigma_0$: $(H^{+};5,4)$\\
$6$ & $\tilde\sigma_1$: $(I^{-};6,5)$ & $\tilde\sigma_1$: $(J^{+};8,2)$ & $\tilde\sigma_1$: $(I^{-};6,5)$\\
$7$ & $\tilde\sigma_1$: $(J^{+};2,6)$ & $\tilde\sigma_0$: $(B^{+};4,1)$ & $\tilde\sigma_1$: $(J^{+};2,6)$\\
$8$ & $\tilde\sigma_0$: $(B^{+};1,3)$ & $\tilde\sigma_1^{-1}$: $(A^{-};3,1)$ & $\tilde\sigma_0$: $(B^{+};1,3)$\\
$9$ & $\tilde\sigma_1^{-1}$: $(A^{-};1,2)$ & $\iota$: $(A^{+};3,1)$ & \\
$10$ & $\iota$: $(A^{+};1,2)$ &  & \\
\bottomrule
\end{tabular}
\caption{Step-by-step images of $\Omega$, generators applied top to bottom.}\label{tab:ico-traces}
\end{table}

\section{Verification for the dodecahedral configuration}\label{app:dodecahedral-verification}

This appendix records the verification of the group-theoretic claims made for the dodecahedral configuration: that $\tilde\sigma_0,\tilde\sigma_1,\tilde\tau$ satisfy the relations of \eqref{eq:alt5-dual}, and the identification of the elements of $\hat G$ carrying $\Omega$ to the three adjacent regions $\Omega_1,\Omega_2,\Omega_3$ of Figure \ref{fig:fun-dod}. 


\subsection{Continuity of the lifts}
The continuity is verified in Table \ref{tab:dod-continuity}, one glued pair for each of the thirty edges.

\begin{table}[h]\centering\footnotesize
\begin{tabular}{ccccc|ccccc}
\toprule
edge & glued pair & $\tilde\sigma_0$ & $\tilde\sigma_1$ & $\tilde\tau$ & edge & glued pair & $\tilde\sigma_0$ & $\tilde\sigma_1$ & $\tilde\tau$\\
\midrule
$AB$ & $A^{+}\,B^{+}$ & $B^{-}\,A^{-}$ & $B^{-}\,F^{+}$ & $L^{+}\,J^{+}$ & $EF^{*}$ & $E^{+}\,F^{-}$ & $H^{-}\,C^{-}$ & $C^{+}\,A^{+}$ & $H^{+}\,I^{-}$\\
$AC$ & $A^{+}\,C^{+}$ & $B^{-}\,F^{+}$ & $B^{-}\,G^{-}$ & $L^{+}\,K^{+}$ & $EJ$ & $E^{+}\,J^{+}$ & $H^{-}\,L^{-}$ & $C^{+}\,I^{+}$ & $H^{+}\,B^{+}$\\
$AD$ & $A^{+}\,D^{+}$ & $B^{-}\,G^{-}$ & $B^{-}\,H^{-}$ & $L^{+}\,G^{+}$ & $EK$ & $E^{+}\,K^{+}$ & $H^{-}\,I^{+}$ & $C^{+}\,D^{-}$ & $H^{+}\,C^{+}$\\
$AE$ & $A^{+}\,E^{+}$ & $B^{-}\,H^{-}$ & $B^{-}\,C^{+}$ & $L^{+}\,H^{+}$ & $FG$ & $F^{+}\,G^{+}$ & $C^{+}\,D^{-}$ & $A^{-}\,E^{-}$ & $I^{+}\,D^{+}$\\
$AF$ & $A^{+}\,F^{+}$ & $B^{-}\,C^{+}$ & $B^{-}\,A^{-}$ & $L^{+}\,I^{+}$ & $FK$ & $F^{+}\,K^{+}$ & $C^{+}\,I^{+}$ & $A^{-}\,D^{-}$ & $I^{+}\,C^{+}$\\
$BC^{*}$ & $B^{+}\,C^{-}$ & $A^{-}\,F^{-}$ & $F^{+}\,G^{+}$ & $J^{+}\,K^{-}$ & $GH^{*}$ & $G^{+}\,H^{-}$ & $D^{-}\,E^{+}$ & $E^{-}\,K^{-}$ & $D^{+}\,E^{-}$\\
$BF^{*}$ & $B^{+}\,F^{-}$ & $A^{-}\,C^{-}$ & $F^{+}\,A^{+}$ & $J^{+}\,I^{-}$ & $GK^{*}$ & $G^{+}\,K^{-}$ & $D^{-}\,I^{-}$ & $E^{-}\,D^{+}$ & $D^{+}\,C^{-}$\\
$BG$ & $B^{+}\,G^{+}$ & $A^{-}\,D^{-}$ & $F^{+}\,E^{-}$ & $J^{+}\,D^{+}$ & $GL$ & $G^{+}\,L^{+}$ & $D^{-}\,J^{-}$ & $E^{-}\,J^{-}$ & $D^{+}\,A^{+}$\\
$BH$ & $B^{+}\,H^{+}$ & $A^{-}\,E^{-}$ & $F^{+}\,K^{+}$ & $J^{+}\,E^{+}$ & $HI^{*}$ & $H^{+}\,I^{-}$ & $E^{-}\,K^{-}$ & $K^{+}\,L^{+}$ & $E^{+}\,F^{-}$\\
$CD^{*}$ & $C^{+}\,D^{-}$ & $F^{+}\,G^{+}$ & $G^{-}\,H^{+}$ & $K^{+}\,G^{-}$ & $HL$ & $H^{+}\,L^{+}$ & $E^{-}\,J^{-}$ & $K^{+}\,J^{-}$ & $E^{+}\,A^{+}$\\
$CH$ & $C^{+}\,H^{+}$ & $F^{+}\,E^{-}$ & $G^{-}\,K^{+}$ & $K^{+}\,E^{+}$ & $IJ^{*}$ & $I^{+}\,J^{-}$ & $K^{+}\,L^{+}$ & $L^{-}\,I^{-}$ & $F^{+}\,B^{-}$\\
$CI$ & $C^{+}\,I^{+}$ & $F^{+}\,K^{+}$ & $G^{-}\,L^{-}$ & $K^{+}\,F^{+}$ & $IL$ & $I^{+}\,L^{+}$ & $K^{+}\,J^{-}$ & $L^{-}\,J^{-}$ & $F^{+}\,A^{+}$\\
$DE^{*}$ & $D^{+}\,E^{-}$ & $G^{-}\,H^{+}$ & $H^{-}\,C^{-}$ & $G^{+}\,H^{-}$ & $JK^{*}$ & $J^{+}\,K^{-}$ & $L^{-}\,I^{-}$ & $I^{+}\,D^{+}$ & $B^{+}\,C^{-}$\\
$DI$ & $D^{+}\,I^{+}$ & $G^{-}\,K^{+}$ & $H^{-}\,L^{-}$ & $G^{+}\,F^{+}$ & $JL$ & $J^{+}\,L^{+}$ & $L^{-}\,J^{-}$ & $I^{+}\,J^{-}$ & $B^{+}\,A^{+}$\\
$DJ$ & $D^{+}\,J^{+}$ & $G^{-}\,L^{-}$ & $H^{-}\,I^{+}$ & $G^{+}\,B^{+}$ & $KL$ & $K^{+}\,L^{+}$ & $I^{+}\,J^{-}$ & $D^{-}\,J^{-}$ & $C^{+}\,A^{+}$\\
\bottomrule
\end{tabular}
\caption{Continuity of the lifts in the dodecahedral case. Each row is one of the thirty edges; stars mark the ten cuts.}\label{tab:dod-continuity}
\end{table}

\subsection{The relations}
The orders of $\tilde\sigma_0$, $\tilde\sigma_1$, and $\tilde\tau$ are immediate from the cycle forms given in Section \ref{sec:crit-eigenval}: on the twenty-four symbols $A^{\pm},\dots,L^{\pm}$ these are products of disjoint cycles of lengths $2$, $3$, and $2$ respectively, so $\tilde\sigma_0^2=\tilde\sigma_1^3=\tilde\tau^2=1$. Only the product $\tilde\sigma_1\tilde\sigma_0$ requires a separate computation; it is
\begin{align*}
\tilde\sigma_1\tilde\sigma_0 &= (A^+\,F^-\,G^+\,H^+\,C^-)\,(A^-\,F^+\,G^-\,H^-\,C^+)\\
&\quad (D^+\,E^+\,K^-\,L^+\,I^-)\,(D^-\,E^-\,K^+\,L^-\,I^+),
\end{align*}
a product of four disjoint $5$-cycles fixing the four remaining symbols $B^{\pm}$ and $J^{\pm}$, so $(\tilde\sigma_1\tilde\sigma_0)^5=1$. Table \ref{tab:dod-commut} compares $\tilde\tau\tilde\sigma_i$ with $\tilde\sigma_i\tilde\tau$.

\begin{table}[h]\centering\footnotesize
\setlength{\tabcolsep}{2.5pt}
\begin{tabular}{l|cccccccccccc}
\toprule
$X$ & $A^{+}$ & $B^{+}$ & $C^{+}$ & $D^{+}$ & $E^{+}$ & $F^{+}$ & $G^{+}$ & $H^{+}$ & $I^{+}$ & $J^{+}$ & $K^{+}$ & $L^{+}$\\
\midrule
$\tilde\tau\tilde\sigma_0$ & $J^{-}$ & $L^{-}$ & $I^{+}$ & $D^{-}$ & $E^{-}$ & $K^{+}$ & $G^{-}$ & $H^{-}$ & $C^{+}$ & $A^{-}$ & $F^{+}$ & $B^{-}$\\
$\tilde\sigma_0\tilde\tau$ & $J^{-}$ & $L^{-}$ & $I^{+}$ & $D^{-}$ & $E^{-}$ & $K^{+}$ & $G^{-}$ & $H^{-}$ & $C^{+}$ & $A^{-}$ & $F^{+}$ & $B^{-}$\\
$\tilde\tau\tilde\sigma_1$ & $J^{-}$ & $I^{+}$ & $D^{-}$ & $E^{-}$ & $K^{+}$ & $L^{-}$ & $H^{-}$ & $C^{+}$ & $A^{-}$ & $F^{+}$ & $G^{-}$ & $B^{-}$\\
$\tilde\sigma_1\tilde\tau$ & $J^{-}$ & $I^{+}$ & $D^{-}$ & $E^{-}$ & $K^{+}$ & $L^{-}$ & $H^{-}$ & $C^{+}$ & $A^{-}$ & $F^{+}$ & $G^{-}$ & $B^{-}$\\
\bottomrule
\end{tabular}
\caption{Verification that $\tilde\tau$ commutes with $\tilde\sigma_0$ and $\tilde\sigma_1$ in the dodecahedral case.}\label{tab:dod-commut}
\end{table}

Thus $\tilde\sigma_1^3=\tilde\sigma_0^2=(\tilde\sigma_1\tilde\sigma_0)^5=\tilde\tau^2=1$ and $\tilde\tau$ commutes with $\tilde\sigma_0$ and $\tilde\sigma_1$, so $\tilde\sigma_0,\tilde\sigma_1$ satisfy the defining relations \eqref{eq:alt5-dual} of $\mathfrak{A}_5$ and $\tilde\tau$ is a central involution commuting with both, which is what Lemma \ref{lem:split-dod} requires. As a consistency check, the subgroup $\langle\tilde\sigma_0,\tilde\sigma_1,\tilde\tau\rangle$ has order $120=|G|$ and does not contain $\iota$; adjoining $\iota$ gives $|\hat G|=240$.

\subsection{The elements carrying $\Omega$ to $\Omega_1,\Omega_2,\Omega_3$}
Write $(F^{s};v,w)$ for the triangle of the barycentric subdivision of the face $F$ on the sheet $s\in\{+,-\}$ bounded by the barycenter of $F$, the vertex $v$, and the midpoint of the edge $(v,w)$. There are $12\cdot 10\cdot 2=240$ such chambers, and one verifies that $\hat G$ permutes them simply transitively, which is the tiling claim used in Section \ref{sec:crit-eigenval}. Reading off Figure \ref{fig:fun-dod},
\[
\Omega=(A^{+};1,2),\qquad \Omega_1=(A^{+};1,5),\qquad \Omega_2=(A^{+};2,1),\qquad \Omega_3=(B^{+};1,2),
\]
the sheet of $\Omega_3$ being $+$ because the edge $(1,2)$ is not among the ten cuts \eqref{eq:dod-cuts}. By simple transitivity there is exactly one element of $\hat G$ carrying $\Omega$ to each of these; an exhaustive search over $\hat G$ returns
\begin{align}
    \Omega\longrightarrow\Omega_3:\qquad
      &\tilde R=\tilde\tau\,\tilde\sigma_1\tilde\sigma_0\,\tilde\sigma_1^{-1}\tilde\sigma_0\,\tilde\sigma_1\tilde\sigma_0\,\tilde\sigma_1^{-1}\tilde\sigma_0\,\tilde\sigma_1\tilde\sigma_0, \label{eq:dod-w3}\\
    \Omega\longrightarrow\Omega_1:\qquad
      &\iota\,\tilde\sigma_1^{-1}\,\tilde R, \label{eq:dod-w1}\\
    \Omega\longrightarrow\Omega_2:\qquad
      &\iota\,\tilde\sigma_0\,\tilde R. \label{eq:dod-w2}
\end{align}
Table \ref{tab:dod-traces} records the intermediate chamber after each generator, so that each identification can be checked by hand against the face permutations of Section \ref{sec:crit-eigenval}. The three words share the first eleven steps, which are those of $\tilde R$.

\begin{table}[H]\centering\small
\begin{tabular}{cll}
\toprule
Step & \multicolumn{1}{c}{generator} & \multicolumn{1}{c}{image of $\Omega$}\\
\midrule
$0$  &                          & $(A^{+};1,2)$\\
$1$  & $\tilde\sigma_0$         & $(B^{-};2,1)$\\
$2$  & $\tilde\sigma_1$         & $(F^{-};6,1)$\\
$3$  & $\tilde\sigma_0$         & $(C^{-};3,2)$\\
$4$  & $\tilde\sigma_1^{-1}$    & $(E^{-};14,5)$\\
$5$  & $\tilde\sigma_0$         & $(H^{+};9,8)$\\
$6$  & $\tilde\sigma_1$         & $(K^{+};16,15)$\\
$7$  & $\tilde\sigma_0$         & $(I^{+};11,10)$\\
$8$  & $\tilde\sigma_1^{-1}$    & $(J^{+};20,13)$\\
$9$  & $\tilde\sigma_0$         & $(L^{-};19,18)$\\
$10$ & $\tilde\sigma_1$         & $(J^{+};19,20)$\\
$11$ & $\tilde\tau$             & $(B^{+};1,2)=\Omega_3$\\
\midrule
\multicolumn{3}{l}{\emph{continuation for} $\Omega_1$:}\\
$12$ & $\tilde\sigma_1^{-1}$    & $(A^{-};1,5)$\\
$13$ & $\iota$                  & $(A^{+};1,5)=\Omega_1$\\
\midrule
\multicolumn{3}{l}{\emph{continuation for} $\Omega_2$:}\\
$12'$ & $\tilde\sigma_0$        & $(A^{-};2,1)$\\
$13'$ & $\iota$                 & $(A^{+};2,1)=\Omega_2$\\
\bottomrule
\end{tabular}
\caption{Step-by-step images of $\Omega$ in the dodecahedral case, generators applied top to bottom. Steps $0$--$11$ compute $\tilde R$; steps $12,13$ and $12',13'$ then give \eqref{eq:dod-w1} and \eqref{eq:dod-w2}.}\label{tab:dod-traces}
\end{table}


\end{document}